\documentclass[11pt,a4paper]{amsart}
\usepackage[T1]{fontenc}
\usepackage[utf8]{inputenc}
\usepackage{lmodern,amsmath,amssymb,mathtools,microtype}
\usepackage[a4paper,textwidth=15.7cm,textheight=23.55cm,centering]{geometry}
\usepackage{xcolor,pgfplots}
\pgfplotsset{compat=1.17}
\usepackage[colorlinks=true,linkcolor=blue!38!black,citecolor=blue!38!black,urlcolor=blue!38!black]{hyperref}
\hypersetup{pdftitle={Energy transfer and Gevrey bounds for cylindrical concentration in forced Navier-Stokes flow},pdfauthor={José Luis Díaz Palencia},pdfsubject={Three-dimensional incompressible Navier-Stokes equations}}
\numberwithin{equation}{section}
\newtheorem{theorem}{Theorem}[section]
\newtheorem{proposition}[theorem]{Proposition}
\newtheorem{corollary}[theorem]{Corollary}

\allowdisplaybreaks[1]
\title[Energy transfer and cylindrical concentration]{Energy transfer and Gevrey bounds for cylindrical concentration in forced Navier--Stokes flow}
\author{Jos\'e Luis D\'iaz Palencia}
\makeatletter
\renewcommand{\@setauthors}{%
  \par\addvspace{14pt}\begingroup\centering
  \normalfont\normalsize\authors\par\nobreak\vspace{3pt}
  \small Department of Mathematics and Education\par\nobreak
  Universidad a Distancia de Madrid (UDIMA), 28400 Collado Villalba, Madrid, Spain\par\nobreak
  \href{mailto:joseluis.diaz.p@udima.es}{\nolinkurl{joseluis.diaz.p@udima.es}}\par
  \endgroup}
\makeatother
\date{November 2026}
\begin{document}
\begin{abstract}
A measurement of kinetic energy inside a thin region of a viscous flow leaves open how that energy reached small spatial scales and how long it can remain there.
For the three-dimensional forced Navier--Stokes equations on $\mathbb R^3$, we give bounds using the local and total kinetic energies, the dimensions of the region and the viscosity. When a cylinder of radius $r$ contains a fraction $\eta^2$ of the kinetic energy, transverse wavenumbers at least $\eta/r$ carry at least one quarter of the observed energy. This gives an explicit lower bound for each Sobolev--Gevrey norm. We prove an energy identity for low modes filtered in as few as one direction at Leray--Hopf regularity. It gives a lower bound on the preceding signed nonlinear transfer after accounting for viscous damping and direct forcing. Independently, a logarithmic estimate bounds the time a moving cylinder can retain the observed energy. Its logarithmic loss is attained in order by smooth divergence-free fields. Quadrature on explicit solenoidal fields tests the Gevrey and dissipation bounds, and a Fourier calculation measures the initial growth and signed transfer of an initially empty frequency tail in an unforced flow.
\end{abstract}
\maketitle

\section{Introduction}\label{sec:intro}
In a viscous flow, a narrow region of intense motion can contain a small fraction of the kinetic energy. Measurements of its width and energy leave two distinct physical questions. How much energy has crossed to short length scales during the preceding viscous time? For how long can the region retain the measured energy given the available dissipation? A filament can have small transverse scales while varying slowly along its axis, so the orientation of the measurement matters. Spectral flux through a cylinder is used to quantify this distinction in numerical studies of forced thin-layer flows \cite[Eq.~(8)]{PoujolVanKanAlexakis2020} and of rotating stratified flows \cite{MarinoEtAl2014}. Here the starting datum is the spatial integral of the squared speed over the observed region. We seek bounds using quantities that can be specified without knowing a rescaled profile.

We consider velocities $u(x,t)\in\mathbb R^3$ and pressures $p(x,t)$ satisfying
\begin{equation}\label{eq:NS}
 \partial_t u+(u\cdot\nabla)u-\nu\Delta u+\nabla p=f,
 \qquad \nabla\cdot u=0,\qquad x\in\mathbb R^3,\quad \nu>0 .
\end{equation}
The kinetic energy per unit density is $\|u(t)\|_2^2/2$. We use the unitary Fourier transform with kernel $(2\pi)^{-3/2}e^{-ix\cdot\xi}$. The Leray projection $\mathbb P$ has symbol $I-\xi\otimes\xi/|\xi|^2$ away from the origin. For $s\ge0$, $a\ge0$ and $0<\alpha\le1$, set
\begin{equation}\label{eq:Gdef}
 \|v\|_{G_a^{s,\alpha}}^2=
 \int_{\mathbb R^3}(1+|\xi|^2)^s e^{2a|\xi|^\alpha}
                         |\widehat v(\xi)|^2\,d\xi .
\end{equation}
We allow the value $+\infty$. For $a>0$, the weight is analytic at $\alpha=1$ and has Gevrey order $1/\alpha$ at $0<\alpha<1$. The choice $a=0$ gives the usual $H^s$ norm.

\subsection{A bound in terms of a cylinder measurement}
The next statement gives a form of the transfer estimate in which the only input from the terminal velocity is the energy in a cylinder. The force may have support at all wavenumbers. Throughout, $\|\cdot\|_2$ denotes the spatial $L^2$ norm. Let $V$ be the plane perpendicular to the cylinder axis, $\pi_V$ the orthogonal projection, and $Q_K$ the Fourier projection onto $|\pi_V\xi|\ge K$. The signed nonlinear flux through this surface is
\[
 \Pi_K(r)=\int_{\mathbb R^3}((u\cdot\nabla)u)(r)\cdot(I-Q_K)u(r)\,dx .
\]
A positive value records energy leaving the lower transverse wavenumbers.

\begin{theorem}[Transfer required by a cylindrical observation]\label{thm:main}
Let $u$ be a Leray--Hopf solution of \eqref{eq:NS} on $[0,T]$ with $f\in L^2(0,T;L^2)$. Suppose $0\le s<t\le T$ and the total energy inequality holds from $s$ to every later time. Assume that $\sup_{[s,t]}\|u\|_2\le E$ and that, at $t$, a cylinder of radius $r_0>0$ contains at least $m^2/2$ kinetic energy, where $0<m\le E$. Hold its transverse plane fixed on $[s,t]$. Set
\[
 K=\frac{m}{E r_0},\qquad \lambda=\nu K^2,\qquad
 \omega(r)=e^{-\lambda(t-r)} .
\]
Then
\begin{align}
 \|u(t)\|_{G_a^{s_0,\alpha}}
 &\ge \tfrac m2(1+K^2)^{s_0/2} e^{aK^\alpha},\qquad s_0\ge0,\label{eq:intro-gevrey}\\
 \int_s^t \omega(r)\Pi_K(r)\,dr
 &\ge \frac{m^2}{8}-\frac{\omega(s)E^2}{2}
       -\frac{1}{2\lambda}\int_s^t\omega(r)\|Q_K\mathbb P f(r)\|_2^2\,dr .\label{eq:intro-flux}
\end{align}
In particular, if $Q_K\mathbb P f=0$ almost everywhere on $[s,t]$ and $2\lambda(t-s)\ge\log(8E^2/m^2)$, then
\begin{equation}\label{eq:intro-positive}
 \int_s^t \omega(r)^2\Pi_K(r)\,dr\ge m^2/16,
 \qquad \operatorname*{ess\,sup}_{s<r<t}\Pi_K(r)\ge\nu K^2 m^2/8 .
\end{equation}
\end{theorem}

The time condition lets viscosity attenuate an unknown earlier tail using only $E$. If its energy was measured at $s$, the proof replaces $E$ in the second term of \eqref{eq:intro-flux} by $\|Q_Ku(s)\|_2$. An observation on a finite cylinder is enough because the infinite cylinder with the same transverse disc contains it. The spectral cutoff is applied to the full field. Multiplying the velocity by an indicator before taking its Fourier transform would introduce frequencies from the edge of the observation region.

A second bound measures the cost of sustaining the observation. Write $L\ge r$ for the axial half-length and $m$ for the local $L^2$ norm. Theorem~\ref{thm:residence} shows that the squared gradient norm required at one time is at least a constant times
\[
 \frac{m^2}{r^2\{1+\min[\log(E/m),\log(L/r)]\}}.
\]
The total viscous dissipation bounds the time integral of this quantity, even when the axis and centre move. In particular, if $T<\infty$, $m(t)\gtrsim(T-t)^\gamma$ and $r(t)\lesssim(T-t)^\beta$ persist for almost every $t$ near $T$, then $\beta<\gamma+1/2$. A bound on the largest velocity alone does not specify either $m(t)$ or $r(t)$. The power-law conclusion requires the stated lower bound on the energy retained in the cylinder.

\subsection{Relation to concentration and regularity estimates}
Localized smoothing relates growth of critical velocity norms to potential singular points \cite{JiaSverak2014,LiOzawaWang2018,BarkerPrange2020}. For example, Barker and Prange obtain concentration of the $L^3$ norm in a ball of parabolic radius under a Type~I hypothesis. Spatial concentration also enters quantitative critical-norm estimates \cite{BarkerPrange2021,Barker2023}, while energy measures describe which sets may carry kinetic energy at a limiting time \cite{LeslieShvydkoy2018}. An $L^3$ lower bound does not by itself furnish a positive fraction of $L^2$ energy. The observations considered here can be made at an ordinary time of a smooth flow or at a time of a finite-energy weak solution.

At a fixed time the estimate that converts spatial concentration into a frequency tail comes from the classical uncertainty principle for two projections \cite{LandauPollak1961,DonohoStark1989,FollandSitaram1997}. Geometric sparseness criteria for Navier--Stokes \cite{Grujic2013} and the implication from spatial to frequency sparseness in \cite[Lemma~2.4]{AlbrittonBradshaw2022} provide related uses of this principle. Isotropic frequency-window criteria and dissipation-wavenumber estimates address which modes control regularity \cite{BradshawGrujic2017,CheskidovShvydkoy2014}. Our observation prescribes a single thin region and its captured kinetic energy. The fraction enters the cutoff explicitly, including when that fraction tends to zero.

Sharp-filter fluxes and forced cascades have been studied from the standpoint of scale locality and of averages over physical regions \cite{AluieEyink2009,DascaliucGrujic2016}. For low frequencies in an isotropic ball one can test the equation against a spectrally truncated velocity \cite[Sec.~3.3]{CheskidovLuo2020}. For a cylindrical or slab cutoff, the low band remains unbounded in the complementary directions. Theorem~\ref{thm:weak} justifies the energy identity for such a band in the Leray energy class \cite{Leray1934}. This step makes it possible to infer a lower bound on signed transfer from a terminal observation. It also gives joint strong continuity of the low modes in time and in the orientation of the cutoff.

Gevrey estimates have traditionally supplied upper bounds on Fourier tails and lower bounds on the scale of spatial analyticity \cite{FoiasTemam1989,GrujicKukavica1998,BaeBiswasTadmor2012}. Estimates of the smallest scales of motion \cite{HenshawKreissReyna1990}, local analyticity with forcing \cite{BradshawGrujicKukavica2015}, and the relation of the maximal analyticity radius to cascades \cite{BiswasFoias2014} motivate the converse question considered here. A measured amount of short-scale energy gives a lower bound on a weighted norm. A specified upper bound on that norm then gives an upper bound on the admissible weight parameter. A field with compact Fourier support can have every finite weight while exceeding a prescribed norm budget. Section~\ref{sec:numerics} quantifies this distinction on a smooth vortex and tests the energy balance for the interaction of two Fourier packets. In particular, it distinguishes an inferred scale from the complete spectrum entering \eqref{eq:intro-gevrey}.

\section{What a spatial energy measurement implies}\label{sec:observation}

Fix a $d$-dimensional subspace $V\subset\mathbb R^3$, $1\le d\le3$, and write $x=y+z$ with $y=\pi_V x\in V$ and $z\in V^\perp$. Let $D\subset V$ be measurable with $0<|D|<\infty$, and let $X_D$ denote multiplication by $\mathbf 1_D(\pi_V x)$. Thus $X_D$ observes the velocity throughout the cylinder $D+V^\perp$. We use the directional Fourier projection $Q_K$ onto $\{|\pi_V\xi|\ge K\}$ and write $H_K(v)=\|Q_K v\|_2$. The quantity $H_K(v)^2/2$ is the kinetic energy per unit density in this whole frequency region. A lower bound for it leaves the distribution of energy inside that region unrestricted.

\begin{theorem}[From a cross-sectional measurement to a frequency tail]\label{thm:observation}
Let $v\in L^2(\mathbb R^3)$ be scalar or vector valued, let $E\ge\|v\|_2$, and suppose that $0<m\le\|X_Dv\|_2$. With $b_d=(2\pi)^{-d/2}|B^d_1|^{1/2}$ and $[y]_+=\max\{y,0\}$, every $K>0$ satisfies
\begin{equation}\label{eq:measurement-tail}
 H_K(v)\ge\big[m-b_d|D|^{1/2}K^{d/2}E\big]_+ .
\end{equation}
In particular, the explicit choice
\begin{equation}\label{eq:measurement-cutoff}
 K_* =\left(\frac{m}{2b_d |D|^{1/2} E}\right)^{2/d}
 \qquad\text{gives}\qquad H_{K_*}(v)\ge m/2 .
\end{equation}
For $a\ge0$, $s\ge0$ and $0<\alpha\le1$, any measured or inferred bound $H_K(v)\ge h>0$ yields
\begin{equation}\label{eq:measurement-weight}
 \|v\|_{G_a^{s,\alpha}}\ge h\langle K\rangle^s e^{aK^\alpha},
 \qquad \langle K\rangle=(1+K^2)^{1/2}.
\end{equation}
If $\|v\|_{G_a^{s,\alpha}}\le M<\infty$, then $M\ge h\langle K\rangle^s$ and
\begin{equation}\label{eq:measurement-budget}
 a\le K^{-\alpha}\log\!\left(\frac{M}{h\langle K\rangle^s}\right).
\end{equation}
\end{theorem}

\begin{proof}
Write $P=I-Q_K$ and let $\mathcal F_V$ be the unitary Fourier transform in $y$, leaving $z$ unchanged. Treat the components of the velocity and the $z$ variable as a single Hilbert space $\mathcal H$. For $d=3$ this is simply the scalar or vector space of values. The partial Fourier transform of $Pv$ vanishes outside $B_K^d$. Its $L^1(V;\mathcal H)$ norm is finite by Cauchy--Schwarz, so the inverse Fourier integral defines a continuous $\mathcal H$-valued representative. For every $y\in V$,
\begin{align*}
 \|(Pv)(y,\cdot)\|_{\mathcal H}
 &\le(2\pi)^{-d/2}\int_{B_K^d}\|(\mathcal F_V v)(\zeta,\cdot)\|_{\mathcal H}\,d\zeta\\
 &\le (2\pi)^{-d/2}|B_K^d|^{1/2}
    \left(\int_{B_K^d}\|(\mathcal F_V v)(\zeta,\cdot)\|_{\mathcal H}^2\,d\zeta\right)^{1/2}
 = b_d K^{d/2}\|Pv\|_2 .
\end{align*}
Integrating the square of this estimate over $D$ gives $\|X_D Pv\|_2\le b_d|D|^{1/2}K^{d/2}E$. Since $v=Pv+Q_Kv$ and $\|X_D Q_Kv\|_2\le H_K(v)$, the triangle inequality gives \eqref{eq:measurement-tail}. Choosing $K$ to make the contribution of the low frequencies at most $m/2$ gives \eqref{eq:measurement-cutoff}.

On the support of $Q_K$ we have $|\xi|\ge|\pi_V\xi|\ge K$. The radial weight $\langle |\xi|\rangle^{2s}e^{2a|\xi|^\alpha}$ is nondecreasing. The definition \eqref{eq:Gdef} therefore gives
\[
 \|v\|_{G_a^{s,\alpha}}^2\ge
 \langle K\rangle^{2s}e^{2aK^\alpha}
 \int_{|\pi_V\xi|\ge K}|\widehat v(\xi)|^2\,d\xi
 \ge \langle K\rangle^{2s}e^{2aK^\alpha} h^2 .
\]
Taking a square root proves \eqref{eq:measurement-weight}, with the same interpretation for an infinite norm. If the norm lies below $M$, division by $h\langle K\rangle^s$ and the monotonicity of the logarithm give \eqref{eq:measurement-budget}. A budget $M<h\langle K\rangle^s$ is incompatible with the observation. At $M=h\langle K\rangle^s$, the logarithm forces $a=0$. If $s>0$ even this boundary value is impossible since the sphere $|\xi|=K$ is null and a nonzero $L^2$ tail gives positive mass to $|\xi|>K$, where the Sobolev weight is strictly larger.
\end{proof}

A measurement in a cylinder of radius $r$ and axial half-length $L$ gives three choices of $V$ and $D$. The axial interval and transverse disc each define an infinite region containing the measured cylinder. For $V=\mathbb R^3$ one takes the finite cylinder itself. With $\eta=m/E$, squaring the equation for $K_*^{d/2}$ gives
\[
 K_*^d=\frac{(2\pi)^d\eta^2}{4|B_1^d|\,|D|}.
\]
For the axial interval, $|B_1^1|=2$ and $|D|=2L$. In the transverse plane, $|B_1^2|=\pi$ and $|D|=\pi r^2$. For the full cylinder, $|B_1^3|=4\pi/3$ and $|D|=2\pi r^2L$. These substitutions give Table~\ref{tab:cylinder}.

\begin{table}[ht]
\centering
\caption{Each frequency region contains squared Fourier norm at least $m^2/4$, or kinetic energy at least $m^2/8$, for the indicated cutoff. The parallel and perpendicular components refer to the cylinder axis.}
\label{tab:cylinder}\vspace{1mm}
\renewcommand{\arraystretch}{1.28}
\begin{tabular}{@{}llc@{}}
\hline
Spatial set used & Fourier condition & Guaranteed cutoff $K$\\
\hline
Transverse disc & $|\xi_{\perp}|\ge K$ & $\eta/r$\\
Axial interval & $|\xi_{\parallel}|\ge K$ & $\pi\eta^2/(8L)$\\
Finite cylinder & $|\xi|\ge K$ & $[3\pi\eta^2/(4r^2L)]^{1/3}$\\
\hline
\end{tabular}
\end{table}

For example, the comparison between the finite-volume and transverse cutoffs reduces to
\[
 \left(\frac{K_{\rm vol}}{K_{\rm disc}}\right)^3
 =\frac{3\pi r}{4L\eta}.
\]
The finite volume thus gives a larger wavenumber when $\eta<3\pi r/(4L)$. The disc identifies the transverse component of the wavevector responsible for its tail. For the isotropic norm \eqref{eq:Gdef}, any of the three frequency regions suffices, so one can use the largest of the three cutoffs in \eqref{eq:measurement-weight}.

\subsection{The optimal scalar tail for a prescribed cross-section}
The coefficient of $E$ in \eqref{eq:measurement-tail} depends on the measure of $D$. To retain the shape of $D$, consider the two-projection concentration operator of Landau and Pollak \cite{LandauPollak1961} and the projection method of Donoho and Stark \cite{DonohoStark1989}. On $L^2(V)$ set $X=\mathbf 1_D$, let $P$ be the orthogonal projection onto the frequency ball $B_K^d$, and put $\rho=\|XP\|$. The operator $A=X\mathcal F_V^{-1}\mathbf 1_{B_K^d}$ has kernel $(2\pi)^{-d/2}\mathbf 1_D(y)e^{iy\cdot\zeta}\mathbf 1_{B_K^d}(\zeta)$. Thus $\|A\|_{\rm HS}^2=(2\pi)^{-d}|D|\,|B_K^d|$. Since $A\mathcal F_V=XP$ and $AA^*=XPX$, the latter is a positive compact operator and
\begin{equation}\label{eq:concentration-operator}
 \rho^2=\lambda_{\max}(XPX),\qquad \rho\le\min\{1,b_d|D|^{1/2}K^{d/2}\}.
\end{equation}
The kernel has strictly positive squared integral, so $\rho>0$. If $\rho=1$, a nonzero eigenvector $x$ with $XPXx=x$ would satisfy $Xx=x$ and $\|Px\|_2^2=\langle XPXx,x\rangle=\|x\|_2^2$. It would therefore be both band-limited and supported in $D$. A band-limited $L^2$ function is real analytic, and a nonzero real analytic function cannot vanish on a set of positive measure. Here $V\setminus D$ has infinite measure. Hence $\rho<1$. On $L^2(\mathbb R^3)$ the corresponding operators act by tensor product with the identity on the complementary variables and the component index. This leaves their norm unchanged.

\begin{proposition}[Projection-angle bound]\label{prop:observation-angle}
Under the assumptions of Theorem~\ref{thm:observation},
\begin{equation}\label{eq:angle-tail}
 H_K(v)\ge \big[m\sqrt{1-\rho^2}-\rho\sqrt{E^2-m^2}\big]_+ .
\end{equation}
For scalar fields with $E=\|v\|_2$ and $m=\|X_Dv\|_2$, equality is attainable at every $m/E\in(0,1]$.
\end{proposition}

\begin{proof}
Normalize $\|v\|_2=1$ and put $\theta=\|X_Dv\|_2$. The lower bound is zero for $\theta\le\rho$. Suppose $\theta>\rho$. If $Pv=0$, then $H_K(v)=1$ and the bound holds. Otherwise put $w=Pv/\|Pv\|_2$ and $p=\|X_Dw\|_2\le \rho$. Applying Cauchy--Schwarz separately on the observation region and its complement gives
\[
 \|Pv\|_2=|\langle v,w\rangle|\le
 \theta p+\sqrt{1-\theta^2}\sqrt{1-p^2}
 \le \theta\rho+\sqrt{1-\theta^2}\sqrt{1-\rho^2}.
\]
For the last inequality, the function of $p$ in the middle increases on $[0,\theta]$. Since $\|Q_Kv\|_2^2=1-\|Pv\|_2^2$, the lower bound for its square is
\[
 1-\big(\theta\rho+\sqrt{1-\theta^2}\sqrt{1-\rho^2}\big)^2
 =\big(\theta\sqrt{1-\rho^2}-\rho\sqrt{1-\theta^2}\big)^2 .
\]
The last parenthesis is positive for $\theta>\rho$. Multiplying the normalized estimate by $\|v\|_2$ first gives \eqref{eq:angle-tail} with the exact measured and total norms. Its right-hand side is nondecreasing in the measured norm and nonincreasing in the upper bound on the total norm, which permits the stated bounds $m$ and $E$.

To obtain equality, work first on $L^2(V)$ and choose a unit eigenvector $x$ of $XPX$ with eigenvalue $\rho^2$. Then $Xx=x$, $\|Px\|_2=\rho$, and $w=Px/\rho$ is a unit band-limited function with $Xw=\rho x$. Introduce
\[
 y=\frac{w-\rho x}{\sqrt{1-\rho^2}} .
\]
Because $Xy=0$, $y$ is orthogonal to $x$. Also $\|y\|_2=1$ and $Py=\sqrt{1-\rho^2}\,w$. For $\rho<\theta\le1$, the unit function $v_\theta=\theta x+\sqrt{1-\theta^2}\,y$ has $\|Xv_\theta\|_2=\theta$ and
\[
 Pv_\theta=\big(\theta\rho+\sqrt{1-\theta^2}\sqrt{1-\rho^2}\big)w .
\]
It gives equality after the preceding square calculation.

For $0<\theta\le\rho$, translate the band-limited function $w$ along a fixed unit direction $e_0\in V$. Write $w_t(y)=w(y-te_0)$. The map $t\mapsto\|Xw_t\|_2$ is continuous by continuity of translations on $L^2$. At $t=0$ it equals $\rho$, and it tends to zero as $t\to\infty$. Indeed, $\widehat w$ belongs to $L^1$ by its bounded support, so $w$ is bounded and vanishes at infinity. Dominated convergence applies on $D$ since $|D|<\infty$. At some $t$ we therefore have $\|Xw_t\|_2=\theta$, while $(I-P)w_t=0$. This proves attainment in the zero-tail regime. For $d<3$, multiplication by any unit function on $V^\perp$ preserves the two measured norms. A scalar multiplication then realizes any prescribed total norm $E>0$.
\end{proof}

For $d=1,2$, the same sharp pairs are limits of pairs for real divergence-free fields. The frequency ball is symmetric, so $XPX$ commutes with complex conjugation and one can take the eigenvector above, and hence each scalar extremizer $v_\theta$, to be real. Fix a real unit function $g\in L^2(V^\perp)$ with Fourier support in its unit ball. Choose a unit vector $b\in V^\perp$ and a unit polarization $e\in\mathbb R^3$ perpendicular to $b$. For $L>1$ set
\[
 F_L(y+z)=v_\theta(y)\sqrt{2}\,g(z)\cos(Lb\cdot z)\,e .
\]
The two translates of $\widehat g$ by $\pm Lb$ have disjoint support. Plancherel thus gives $\|\sqrt{2}g\cos(Lb\cdot z)\|_2=1$. Both the observation multiplier and the Fourier cutoff act only on $y$, so $\|F_L\|_2=1$, $\|X_D F_L\|_2=\theta$ and $H_K(F_L)=\|(I-P)v_\theta\|_2$. Let $\mathbb P_\xi$ be the Leray symbol and write $\xi=\zeta+\kappa$ with $\zeta\in V$, $\kappa\in V^\perp$. Disjointness gives
\[
 \|(I-\mathbb P)F_L\|_2^2=
 \frac12\sum_{\varepsilon=\pm1}\iint |\widehat v_\theta(\zeta)|^2|\widehat g(\kappa)|^2
      |(I-\mathbb P_{\zeta+\kappa+\varepsilon Lb})e|^2\,d\kappa\,d\zeta .
\]
For fixed $\zeta,\kappa$, the unit direction of the symbol tends to $\varepsilon b$, orthogonal to $e$. The last factor tends to zero and is bounded by one. Dominated convergence proves that $\|\mathbb P F_L-F_L\|_2\to0$. After normalizing by $\|\mathbb P F_L\|_2\to1$, the real solenoidal fields thus give the same limiting pair of measured and tail norms. The construction asserts optimality for these directional observations. The high frequency in $V^\perp$ introduced by the modulation can itself contribute to an isotropic Gevrey norm.

\subsection{Limits imposed by the captured energy fraction}
For $D=B_r^d$ the cutoff in \eqref{eq:measurement-cutoff} is a dimensional constant times $r^{-1}(m/E)^{2/d}$. To test both powers on incompressible velocities, take a nonzero constant vector $e$ and define
\[
 \widehat U(\xi)=\chi(|\xi|)\left(I-\frac{\xi\otimes\xi}{|\xi|^2}\right)e ,
\]
with a nonnegative, nonzero radial cutoff $\chi\in C_c^\infty((1/2,1))$. Then $U$ is real, solenoidal and Schwartz. The mean of $\omega\otimes\omega$ over the unit sphere is $I/3$. Thus $U(0)$ is a positive constant times $e$, so the field has nonzero energy near the centre of the observation.

First set $U_r(x)=r^{-3/2}U(x/r)$. Its Fourier transform is $r^{3/2}\widehat U(r\xi)$, and $\|U_r\|_2=\|U\|_2$. The change of variable $x=r x'$ yields
\[
 \frac{\|\mathbf 1_{\{|\pi_Vx|<r\}}U_r\|_2}{\|U_r\|_2}
 =\frac{\|\mathbf 1_{\{|\pi_Vx'|<1\}}U\|_2}{\|U\|_2}>0 .
\]
All frequencies of $U_r$ satisfy $|\xi|\le1/r$. Thus no cutoff growing faster than $1/r$ can guarantee a positive tail at this fixed fraction. Moreover, $\|U_r\|_{G_a^{s,\alpha}}\le\langle r^{-1}\rangle^s e^{ar^{-\alpha}}\|U\|_2$, matching the power $r^{-\alpha}$ of the general lower bound up to constants in the exponent.

To test the exponent of the observed fraction, keep $U$ fixed and shrink the observation region. The function $G(y)=\int_{V^\perp}|U(y+z)|^2\,dz$ is continuous by Schwartz decay and satisfies $G(0)>0$. For $d=3$ interpret $G$ as $|U|^2$. Hence
\[
 \int_{|\pi_Vx|<r}|U(x)|^2\,dx
 =\int_{|y|<r}G(y)\,dy=|B_1^d|r^d\big(G(0)+o(1)\big).
\]
The measured ratio $\eta_r=m_r/\|U\|_2$ is therefore of order $r^{d/2}$. A putative cutoff proportional to $r^{-1}\eta_r^\beta$ with $\beta<2/d$ would grow like $r^{-1+\beta d/2}$ and eventually exceed the spectral support of $U$. The power $2/d$ in the dimensional estimate cannot be reduced uniformly, even for real smooth solenoidal fields.

\section{Directional energy transfer at Leray--Hopf regularity}\label{sec:weak}

The cutoff supplied by a spatial observation acts only in $V$. For a slab in physical space the complementary low-frequency region retains arbitrarily large frequencies in two directions. The issue in applying the energy equation is to justify testing the nonlinear term against this partially filtered velocity at the available regularity.

On a finite interval $[0,T]$, let $u\in C_{\rm w}([0,T];L^2)\cap L^2(0,T;H^1)$ be a Leray--Hopf solution, with force $f\in L^1(0,T;L^2)$. The weakly continuous representative is used at every evaluation time. We call $s$ an energy time if the global energy inequality starting at $s$ holds for every $t\in[s,T]$. More precisely, at such a time $s$ one has
\[
 \tfrac12\|u(t)\|_2^2+\nu\int_s^t\|\nabla u(r)\|_2^2\,dr
 \le \tfrac12\|u(s)\|_2^2+\int_s^t\langle f(r),u(r)\rangle\,dr
 \qquad(s\le t\le T).
\]
The Leray--Hopf inequality gives this property at $s=0$ and for almost every $s\in(0,T)$. Weak continuity gives $\sup_{[0,T]}\|u\|_2<\infty$ by the uniform boundedness principle. The force pairing is therefore absolutely integrable. Write $P_K=I-Q_K$, $H_K(t)=\|Q_Ku(t)\|_2$, and set
\begin{align}
 \Pi_K(t)&=\int_{\mathbb R^3} ((u\cdot\nabla)u)(t)\cdot P_Ku(t)\,dx,\label{eq:weakflux}\\
 F_K(t)&=\langle Q_K f(t),Q_Ku(t)\rangle,
 &D_K(t)&=\|\nabla Q_Ku(t)\|_2^2-K^2 H_K(t)^2\ge0 .\notag
\end{align}
With this sign convention positive $\Pi_K$ is a net loss of kinetic energy from the low band through advection. Only the solenoidal part of the force contributes, because $Q_Ku$ is divergence free.

\begin{theorem}[Directional energy balance]\label{thm:weak}
For every fixed $V$ of dimension $d\in\{1,2,3\}$ and $K>0$, $P_Ku\in C([0,T];L^2)$. For almost every $r$,
\begin{equation}\label{eq:weakflux-bound}
 |\Pi_K(r)|\le C_d K^{d/2}\|u(r)\|_2^{(d+1)/2}
                             \|\nabla u(r)\|_2^{(5-d)/2} .
\end{equation}
For any $0\le s\le t\le T$ the low modes satisfy
\begin{equation}\label{eq:weaklow}
 \tfrac12\|P_Ku(t)\|_2^2+\nu\int_s^t\|\nabla P_Ku\|_2^2\,dr
 =\tfrac12\|P_Ku(s)\|_2^2+\int_s^t(\langle f,P_Ku\rangle-\Pi_K)\,dr.
\end{equation}
If $s$ is an energy time, put $w(r)=\exp[-2\nu K^2(t-r)]$. Then
\begin{equation}\label{eq:weakhigh}
 \tfrac12 H_K(t)^2+\nu\int_s^t w D_K\,dr
 \le \tfrac12 w(s)H_K(s)^2+\int_s^t w(\Pi_K+F_K)\,dr .
\end{equation}
Equality holds on intervals on which the total energy balance holds with equality for all subintervals.
\end{theorem}

\begin{proof}
Write $x=y+z$, where $y\in V$, $z\in V^\perp$, and let $n=3-d$. Suppose first that $h\in H^1$ has directional Fourier support $|\pi_V\xi|\le K$. After transforming only in $y$, the function $\mathcal F_y h(\cdot,z)$ vanishes outside $B_K^d$ for almost every $z$, by Fubini and Plancherel in $z$. Fourier inversion in $y$ and Cauchy--Schwarz give
\[
 \|h(\cdot,z)\|_{L^\infty_y}
 \le (2\pi)^{-d/2}|B_K^d|^{1/2}
       \|\mathcal F_yh(\cdot,z)\|_{L^2(V)}
 = b_d K^{d/2}\|h(\cdot,z)\|_{L^2_y}.
\]
For $v\in H^1$ define $g_v(z)=\|v(\cdot,z)\|_{L^2_y}$. For any coordinate direction $e$ in $V^\perp$,
\[
 |g_v(z+\tau e)-g_v(z)|\le
       \|v(\cdot,z+\tau e)-v(\cdot,z)\|_{L^2_y}.
\]
The difference quotient criterion for $H^1$ in each coordinate gives $\|\nabla_zg_v\|_2\le\|\nabla_zv\|_2$ and Fubini gives $\|g_v\|_2=\|v\|_2$.

When $n\in\{1,2\}$ the precise interpolation needed here is
\[
 \|g\|_4\le C_n\|g\|_2^{1-n/4}\|\nabla g\|_2^{n/4}.
\]
For $n=1$, integrate $(g^2)'$ to obtain $\|g\|_\infty^2\le2\|g\|_2\|g'\|_2$ and then use $\|g\|_4^4\le\|g\|_\infty^2\|g\|_2^2$. For $n=2$ and real $g\in C_c^\infty$, integrate $\partial_i(g^2)$ along the $i$th coordinate line for each $i=1,2$. Multiplying the two pointwise bounds on $|g|^2$ and integrating gives
\[
 \int_{\mathbb R^2}|g|^4
 \le4\left(\int_{\mathbb R^2}|g\,\partial_1g|\right)
       \left(\int_{\mathbb R^2}|g\,\partial_2g|\right)
 \le 2\|g\|_2^2\|\nabla g\|_2^2 .
\]
Density extends these estimates to the real $H^1$ functions $g_v$ and $g_h$. Applying the directional Fourier bound to $h$, then H\"older to $g_vg_h$, yields
\begin{align*}
 \big\||v|\,|h|\big\|_2^2
 &\le b_d^2K^d\int_{V^\perp}g_v(z)^2g_h(z)^2\,dz
 \le b_d^2K^d\|g_v\|_4^2\|g_h\|_4^2 .
\end{align*}
In particular,
\begin{equation}\label{eq:weakproduct}
 \big\||v|\,|h|\big\|_2\le C_d K^{d/2}
 \big(\|v\|_2\|h\|_2\big)^{1-n/4}
 \big(\|\nabla_z v\|_2\|\nabla_z h\|_2\big)^{n/4} .
\end{equation}
For $n=0$ the last factor is omitted and full Fourier inversion gives the same conclusion directly. Put $v=u(r)$ and $h=P_Ku(r)$. The cutoff is contractive on $L^2$ and commutes with derivatives. Thus
\[
 |\Pi_K(r)|
 \le \|\nabla u(r)\|_2\big\||u(r)|\,|P_Ku(r)|\big\|_2
 \le C_d K^{d/2}\|u(r)\|_2^{2-n/2}
              \|\nabla u(r)\|_2\|\nabla_z u(r)\|_2^{n/2}.
\]
Replacing the complementary gradient by the full gradient gives \eqref{eq:weakflux-bound}, since $2-n/2=(d+1)/2$ and $1+n/2=(5-d)/2$. For $d=1$ the gradient occurs to power two, exactly the time integrability furnished by the energy inequality. For $d=2,3$ the exponent is smaller and the time interval is finite.

To justify the energy test for an arbitrary Leray--Hopf trajectory, let $b=(u\cdot\nabla)u$. One has
\[
 \|b(r)\|_1\le\|u(r)\|_2\|\nabla u(r)\|_2,
 \qquad
 \|b(r)\|_{H^{-2}}^2
 \le (2\pi)^{-3}\|b(r)\|_1^2
                   \int_{\mathbb R^3}(1+|\xi|^2)^{-2}\,d\xi .
\]
The last integral is finite in dimension three. Consequently $b\in L^2(0,T;H^{-2})$ and the solenoidal weak formulation gives
\[
 \partial_t u=\nu\Delta u-\mathbb P b+\mathbb P f
       \quad\hbox{in }\mathcal D'((0,T);H^{-2}).
\]
Indeed, $\mathbb P$ is a bounded self-adjoint Fourier multiplier in the $H^{-2},H^2$ duality. Testing the projected equation against an $H^2$ spatial function is equivalent to testing the weak formulation against its solenoidal projection, by density of smooth solenoidal test fields in the solenoidal $H^2$ subspace. All three terms on the right belong to $L^1(0,T;H^{-2})$.

For $L>0$ define $P_{K,L}=P_K\mathbf1_{\{|D|<L\}}$. This compact-frequency projection sends $H^{-2}$ to $L^2$ with operator norm at most $1+L^2$, as follows by bounding $(1+|\xi|^2)^2$ inside the frequency ball. Therefore $v_L=P_{K,L}u\in W^{1,1}(0,T;L^2)$ and
\[
 \partial_t v_L=\nu\Delta v_L-P_{K,L}\mathbb P b+P_{K,L}\mathbb P f
       \quad\hbox{in }L^1(0,T;L^2).
\]
Its absolutely continuous representative equals $P_{K,L}u(t)$ at every time, since the representatives are weakly continuous and agree almost everywhere. Each $v_L(t)$ is solenoidal, belongs to $H^2$ and has bounded Fourier support. Hence $\langle P_{K,L}\mathbb P b,v_L\rangle_{L^2}=\langle b,v_L\rangle_{H^{-2},H^2}=\int b\cdot v_L\,dx$. In the last equality $b\in L^1$ and $v_L\in H^2\hookrightarrow L^\infty$. The same projector identity applies to $f$. The Hilbert-space chain rule for $\|v_L\|_2^2/2$ and spatial integration by parts now give, for all $0\le s\le t\le T$,
\[
 \tfrac12\|v_L(t)\|_2^2+\nu\int_s^t\|\nabla v_L\|_2^2\,dr
 =\tfrac12\|v_L(s)\|_2^2+\int_s^t
             \bigl(\langle f,v_L\rangle-\textstyle\int b\cdot v_L\,dx\bigr)\,dr .
\]

At every endpoint $a\in[0,T]$, $\|v_L(a)-P_Ku(a)\|_2\to0$ by Plancherel applied to the fixed element $u(a)$. At almost every $r$ one also has $\|v_L(r)-P_Ku(r)\|_{H^1}\to0$. Apply \eqref{eq:weakproduct} with $h=(P_{K,L}-P_K)u$ to see that $\int b(r)\cdot h(r)\,dx\to0$ for almost every $r$. The difference is bounded by a constant times the integrable right-hand side of \eqref{eq:weakflux-bound}, since both cutoffs act contractively on each derivative. The dissipation and force integrands are bounded in absolute value by $\|\nabla u(r)\|_2^2$ and $\|f(r)\|_2\|u(r)\|_2$, respectively. Dominated convergence proves \eqref{eq:weaklow} for every pair of endpoints. Taking $s=0$ shows that $t\mapsto\|P_Ku(t)\|_2^2$ is absolutely continuous. The weak continuity of $P_Ku$ and convergence of its norms at each time then give strong continuity in $L^2$.

For an energy time $a\le t$, subtract \eqref{eq:weaklow} from the total energy inequality. Orthogonality of $P_K$ and $Q_K$, also on each derivative, yields
\[
 Y(t)\le Y(a)+\int_a^t G(r)\,dr,\qquad
 Y=H_K^2/2,\quad G=\Pi_K+F_K-\nu\|\nabla Q_Ku\|_2^2.
\]
Fix the terminal time $t$ and an energy time $s$. For any $\kappa>0$ set $w_\kappa(r)=e^{-\kappa(t-r)}$. Combine the inequality starting at $s$, with weight $w_\kappa(s)$, and the inequalities valid for almost every $a\in(s,t)$, with measure $\kappa w_\kappa(a)\,da$. The weights sum to one. Since $G\in L^1$, Fubini's theorem gives
\begin{align*}
 &w_\kappa(s)\int_s^tG(r)\,dr+
 \int_s^t\kappa w_\kappa(a)\int_a^t G(r)\,dr\,da\\
 &\qquad=\int_s^t\left[w_\kappa(s)+\int_s^r\kappa w_\kappa(a)\,da\right]G(r)\,dr
 =\int_s^t w_\kappa G\,dr .
\end{align*}
It follows that $Y(t)\le w_\kappa(s)Y(s)+\int_s^t w_\kappa(G+\kappa Y)\,dr$. This averaging argument uses admissible starting times and retains the value of the weakly continuous representative at the chosen terminal time. Taking $\kappa=2\nu K^2$ gives $G+\kappa Y=\Pi_K+F_K-\nu D_K$, which proves \eqref{eq:weakhigh}. If the total balance holds with equality for all subintervals, all inequalities in the averaging argument are equalities.
\end{proof}

In particular, let $h>0$ be any lower bound for $H_K(t)$ supplied by Theorem~\ref{thm:observation} or Proposition~\ref{prop:observation-angle}. Then
\begin{equation}\label{eq:weak-work}
 \int_s^t w\Pi_K\,dr\ \ge\ \tfrac12\big(h^2-w(s)H_K(s)^2\big)-\int_s^t wF_K\,dr
     +\nu\int_s^t w D_K\,dr .
\end{equation}
If $Q_K\mathbb P f=0$ almost everywhere on the interval, then $F_K=0$ almost everywhere, even when the force does substantial work on the low modes. For general forces the term is signed, and a measured upper bound for its integral suffices to use \eqref{eq:weak-work}.

\subsection{Proof of the cylindrical transfer estimate}
\begin{proof}[Proof of Theorem~\ref{thm:main}]
The transverse disc has area $\pi r_0^2$ and $b_2=1/(2\sqrt\pi)$. Its inverse image contains the cylinder, so \eqref{eq:measurement-tail} gives
\[
 H_K(t)\ge m-b_2(\pi r_0^2)^{1/2}KE=m/2
       \qquad\text{for }K=m/(Er_0).
\]
On the retained frequencies $|\xi|\ge|\pi_V\xi|\ge K$, so \eqref{eq:measurement-weight} gives \eqref{eq:intro-gevrey}. In particular $Y(t)=H_K(t)^2/2\ge m^2/8$.

Write $\lambda=\nu K^2$. The pointwise Cauchy--Schwarz and Young inequalities give
\[
 F_K(r)\le\|Q_K\mathbb P f(r)\|_2\,H_K(r)
 \le (2\lambda)^{-1}\|Q_K\mathbb P f(r)\|_2^2+\lambda Y(r).
\]
The high-band dissipation satisfies $\nu\|\nabla Q_Ku(r)\|_2^2\ge2\lambda Y(r)$ by Plancherel. In the averaging formula just proved, take $\kappa=\lambda$ and let $\omega(r)=e^{-\lambda(t-r)}$. The last two inequalities imply
$G+\lambda Y\le\Pi_K+(2\lambda)^{-1}\|Q_K\mathbb P f\|_2^2$ almost everywhere. The squared force norm is integrable by the assumption of Theorem~\ref{thm:main}. Using $Y(s)\le E^2/2$ in that formula proves \eqref{eq:intro-flux}.

When $Q_K\mathbb P f=0$ almost everywhere, $F_K=0$ and \eqref{eq:weakhigh} retains the full damping weight $w=\omega^2$. Since $D_K\ge0$,
\[
 \int_s^t \omega^2\Pi_K\,dr
 \ge Y(t)-\omega(s)^2Y(s)
 \ge \frac{m^2}{8}-\frac{E^2}{2}e^{-2\lambda(t-s)}.
\]
If $2\lambda(t-s)\ge\log(8E^2/m^2)$, the subtracted term is at most $m^2/16$. Moreover $\int_s^t\omega^2\,dr=(1-e^{-2\lambda(t-s)})/(2\lambda)\le1/(2\lambda)$. Dividing the positive lower bound by the weight integral gives $\operatorname*{ess\,sup}_{s<r<t}\Pi_K(r)\ge\lambda m^2/8$, proving \eqref{eq:intro-positive}.
\end{proof}

For example, suppose the measured energy in the cylinder is at least $E^2/8$, one quarter of the upper bound $E^2/2$. Choosing $m=E/2$ gives $K=1/(2r_0)$ and $\lambda=\nu/(4r_0^2)$. If $Q_K\mathbb P f=0$ on the interval, the preceding time requirement is $t-s\ge2r_0^2\log(32)/\nu$ with $s$ an energy time. On this interval the weighted signed transfer is at least $E^2/64$, and its essential supremum is at least $\nu E^2/(128r_0^2)$. For a force with a nonzero high-frequency component, \eqref{eq:intro-flux} accounts for that component using its weighted squared norm. Energy initially present in the high modes is accounted for by the decaying term at $s$.

\begin{corollary}[Enstrophy required on the observation interval]\label{cor:enstrophy-window}
Suppose $s<t$, $s$ is an energy time, $E\ge\sup_{[s,t]}\|u\|_2>0$, and $0\le h\le H_K(t)$. Put $W=\int_s^t w\,dr$ and
\[
 B_* =\left[\tfrac12\big(h^2-w(s)H_K(s)^2\big)-\int_s^t wF_K\,dr\right]_+ .
\]
Define $A=\int_s^t w\|\nabla u\|_2^2\,dr$ and $A_\perp=\int_s^t w\|\nabla_{V^\perp}u\|_2^2\,dr$. The total gradient satisfies
\begin{equation}\label{eq:weak-enstrophy}
 \int_s^t w\|\nabla u\|_2^2\,dr\ \ge\
 \left(\frac{B_*}{C_d K^{d/2} E^{(d+1)/2}W^{(d-1)/4}}\right)^{4/(5-d)}.
\end{equation}
For $d=1,2$ one also obtains the following bound on the derivatives in the complementary directions.
\begin{equation}\label{eq:weak-transverse-enstrophy}
 B_*\le C_d K^{d/2} E^{(d+1)/2} A^{1/2} A_\perp^{(3-d)/4} W^{(d-1)/4}.
\end{equation}
In particular, a positive $B_*$ and an upper bound on $A$ give a lower bound on $A_\perp$.
\end{corollary}
\begin{proof}
The term containing $D_K$ in \eqref{eq:weak-work} is nonnegative. If the expression inside the positive part defining $B_*$ is positive, it is at most $\int_s^t w\Pi_K\,dr$. If it is nonpositive, $B_*=0$. In both cases $B_*\le\int_s^t w|\Pi_K|\,dr$. Put $p=(5-d)/4\in[1/2,1]$. Applying \eqref{eq:weakflux-bound} and H\"older for the finite measure $d\mu=w\,dr$ gives
\[
 B_*\le C_dK^{d/2}E^{(d+1)/2}
 \int_s^t(\|\nabla u\|_2^2)^p\,d\mu
 \le C_dK^{d/2}E^{(d+1)/2} A^pW^{1-p}.
\]
For $p=1$ the final bound is the definition of $A$. Raising the resulting inequality to the power $1/p$ gives \eqref{eq:weak-enstrophy}.

Retaining the complementary derivatives in the proof of \eqref{eq:weakflux-bound} instead gives an integrand bounded, up to the same prefactor, by $\|\nabla u\|_2\|\nabla_{V^\perp}u\|_2^{(3-d)/2}$. Cauchy--Schwarz with respect to $\mu$ bounds its integral by
\[
 A^{1/2}
 \left[\int_s^t\big(\|\nabla_{V^\perp}u\|_2^2\big)^{(3-d)/2}\,d\mu\right]^{1/2}
 \le A^{1/2}A_\perp^{(3-d)/4}W^{(d-1)/4}.
\]
Here $(3-d)/2=1$ for $d=1$ and $1/2$ for $d=2$, so the last inequality follows from the definition or Cauchy--Schwarz, respectively. This proves \eqref{eq:weak-transverse-enstrophy}.
\end{proof}
For divergence-free fields on $\mathbb R^3$, Plancherel gives $\|\nabla u\|_2^2=\|\nabla\times u\|_2^2$. Thus \eqref{eq:weak-enstrophy} also bounds the time-integrated enstrophy, with the convention that enstrophy is the squared $L^2$ vorticity norm.

\subsection{Continuity under changes of observation direction}
A bounded directional band can contain arbitrarily high spatial frequencies. The continuity assertion in Theorem~\ref{thm:weak} shows which part of the spectrum can carry an $L^2$ discontinuity in time, even when the observation direction changes. Write $P_{K,V}$ and $Q_{K,V}$ to display the dependence on $V$, and equip the Grassmannian $\mathrm{Gr}(d,3)$ with the metric $\|\pi_{V_1}-\pi_{V_2}\|_{\rm op}$.

\begin{corollary}[Directional characterization of strong time traces]\label{cor:rotating-traces}
For every fixed $K>0$ the map $(t,V)\mapsto P_{K,V}u(t)$ is strongly continuous into $L^2$. For any sequence $t_j\to t$ in $[0,T]$,
\begin{equation}\label{eq:weak-uniform-low}
 \lim_{j\to\infty}\sup_{V\in\mathrm{Gr}(d,3)}
       \|P_{K,V}(u(t_j)-u(t))\|_2=0.
\end{equation}
For every choice of subspaces $V_{j,K}\in\mathrm{Gr}(d,3)$ one has
\begin{equation}\label{eq:weak-tail-trace}
 \limsup_{j\to\infty}\|u(t_j)-u(t)\|_2
 =\lim_{K\to\infty}\limsup_{j\to\infty}\|Q_{K,V_{j,K}}u(t_j)\|_2 .
\end{equation}
In particular, strong convergence along $t_j$ is equivalent to directional tail tightness for a single choice of observation directions, and then holds for every such choice.
\end{corollary}
\begin{proof}
For any fixed $v\in L^2$, the map $V\mapsto P_{K,V}v$ is strongly continuous. Indeed, if $V_j\to V$, its symbols converge almost everywhere off $\{|\pi_V\xi|=K\}$, a null set, and dominated convergence applies. If also $t_j\to t$, for $\phi\in L^2$ write
\begin{align*}
 \big\langle P_{K,V_j}u(t_j)-P_{K,V}u(t),\phi\big\rangle
 ={}&\big\langle u(t_j),(P_{K,V_j}-P_{K,V})\phi\big\rangle\\
 &+\big\langle u(t_j)-u(t),P_{K,V}\phi\big\rangle .
\end{align*}
The first term tends to zero by the strong convergence on the fixed test field and the uniform $L^2$ bound on $u$. The second tends to zero by the weak continuity of $u$. This proves joint weak continuity.

The scalar functions $t\mapsto\|P_{K,V}u(t)\|_2^2$ have a common modulus of continuity. By \eqref{eq:weaklow}, half the absolute difference of their values at $t_1,t_2$ is bounded by the integral over the interval between these times of
\[
 \nu\|\nabla u\|_2^2+\|f\|_2\|u\|_2+
 C_d K^{d/2}\|u\|_2^{(d+1)/2}\|\nabla u\|_2^{(5-d)/2}.
\]
This integrand is independent of $V$ and belongs to $L^1(0,T)$. Compare $\|P_{K,V_j}u(t_j)\|_2^2$ first with $\|P_{K,V_j}u(t)\|_2^2$ using this common time modulus, then with $\|P_{K,V}u(t)\|_2^2$ using fixed-time continuity in $V$. Both differences tend to zero. Together with weak convergence this gives joint strong continuity. Compactness of $[0,T]\times\mathrm{Gr}(d,3)$ implies uniform continuity and proves \eqref{eq:weak-uniform-low}.

Put $z_j=u(t_j)-u(t)$ and $q(K)=\|\mathbf 1_{\{|D|\ge K\}}u(t)\|_2$. For every $V$, the triangle inequality and $\{|\pi_V\xi|\ge K\}\subset\{|\xi|\ge K\}$ give
\[
 \big|\|z_j\|_2-\|Q_{K,V}u(t_j)\|_2\big|
 \le\|P_{K,V}z_j\|_2+q(K).
\]
Equation~\eqref{eq:weak-uniform-low} makes the first term tend uniformly to zero for fixed $K$. Thus for each $K>0$ the two upper limits in $j$ differ by at most $q(K)$, uniformly in the selected $V_{j,K}$. Since $q(K)\to0$ by Plancherel, the outer limit exists and equals $\limsup_j\|z_j\|_2$. This proves \eqref{eq:weak-tail-trace} for the stated order of limits.
\end{proof}

\section{Transverse concentration and viscous dissipation}\label{sec:residence}

An energy measurement in a cylinder also gives a lower bound on the squared velocity gradient. In a filament the two transverse variables are at the critical dimension for first-order Sobolev embedding. The relevant loss is logarithmic. A related variational calculation gives the planar condenser capacity $2\pi/\log(R/r)$ for concentric discs of radii $r<R$ \cite[Eq.~(2.4)]{BozzolaBrasco2026}. For the relation between local $L^2$ estimates and Sobolev capacity see \cite{Mazya2011}. In the cylinder estimate below, the observed fraction of energy and the finite axial length give two separate upper cutoffs for the logarithm.

For a centre $y\in\mathbb R^3$, a unit vector $e$ and $0<r\le L\le\infty$, let
\[
 C_{r,L}(y,e)=\{x:\ |(x-y)-((x-y)\cdot e)e|<r,\quad |(x-y)\cdot e|<L\}.
\]
For $E\ge m>0$ write
\[
 \mathcal L(r,L,E,m)=1+\min\{\log(E/m),\log(L/r)\},
 \qquad \log(\infty)=\infty.
\]
The projection of the gradient onto the plane perpendicular to $e$ is denoted by $\nabla_h$, with the convention $h=(x_1,x_2)$ after rotation to $e=e_3$.

\begin{theorem}[Dissipation required by a cylindrical observation]\label{thm:residence}
Let $v\in H^1(\mathbb R^3)$ be scalar or vector valued, $E=\|v\|_2$, and $m=\|v\|_{L^2(C_{r,L}(y,e))}>0$. Then
\begin{align}
 m^2 &\le \bigl[4+2\log(E/m)\bigr]r^2\|\nabla_h v\|_2^2,\label{eq:capacity-mass}\\
 m^2 &\le \bigl[\tfrac52+\tfrac12\log(2L/r)\bigr]r^2\|\nabla v\|_2^2
                \qquad (L<\infty).\label{eq:capacity-aspect}
\end{align}
In particular,
\begin{equation}\label{eq:capacity-cylinder}
 m^2\le 4r^2\,\mathcal L(r,L,E,m)\,\|\nabla v\|_2^2 .
\end{equation}
If $u$ is a forced Leray--Hopf solution on a finite interval $I$, write $E_* =\operatorname*{ess\,sup}_{I}\|u(t)\|_2$ and $D_I=\int_I\|\nabla u(t)\|_2^2\,dt$. The centre, axis, radius and half-length may be measurable functions of time. With $m(t)=\|u(t)\|_{L^2(C_{r(t),L(t)}(y(t),e(t)))}$ one has
\begin{equation}\label{eq:residence}
 \int_{I\cap\{m>0\}}
 \frac{m(t)^2}{r(t)^2\,\mathcal L(r(t),L(t),E_*,m(t))}\,dt
 \le 4 D_I .
\end{equation}
\end{theorem}

\begin{proof}
A rigid motion takes the cylinder to $C=C_{r,L}(0,e_3)$. Take the unitary partial Fourier transform in $x_h$ with values in $H=L^2(\mathbb R_{x_3})$ or its vector-valued analogue. For a horizontal frequency annulus $A$, let $v_A$ denote its sharp Fourier projection. Its inverse Fourier integral and the area $\pi r^2$ of the transverse disc give
\begin{equation}\label{eq:capacity-disc-inversion}
 \|v_A\|_{L^2(C)}
 \le \sqrt\pi\,r\,\|v_A\|_{L^\infty_{x_h}H}
 \le \frac{r}{2\sqrt\pi}\int_A\|\widehat v_h(\xi_h,\cdot)\|_H\,d\xi_h ,
\end{equation}
whenever the last integral is finite. Here $\widehat v_h$ denotes the partial Fourier transform of the full field. For $A_0=\{|\xi_h|<k\}$, Cauchy--Schwarz gives $\|v_{A_0}\|_{L^2(C)}\le rkE/2$. Choose $k=m/(rE)$. Then $0<k\le r^{-1}$ and the low band accounts for at most $m/2$.

Put $A_1=\{k\le|\xi_h|<r^{-1}\}$, $A_2=\{|\xi_h|\ge r^{-1}\}$ and $G_j=\|\nabla_h v_{A_j}\|_2$ for $j=1,2$. Using $\int_{A_1}|\xi_h|^{-2}\,d\xi_h=2\pi\log(1/(rk))$ in \eqref{eq:capacity-disc-inversion}, and Plancherel on $A_2$, gives
\[
 \|v_{A_1}\|_{L^2(C)}\le r\sqrt{\tfrac12\log(E/m)}\,G_1,
 \qquad
 \|v_{A_2}\|_{L^2(C)}\le\|v_{A_2}\|_2\le rG_2 .
\]
When $m=E$, the middle annulus is empty. By the triangle inequality, Cauchy--Schwarz in the two band indices and Fourier orthogonality,
\[
 \frac{m^2}{4}
 \le r^2\bigl(1+\tfrac12\log(E/m)\bigr)(G_1^2+G_2^2)
 \le r^2\bigl(1+\tfrac12\log(E/m)\bigr)\|\nabla_h v\|_2^2 ,
\]
which proves \eqref{eq:capacity-mass}.

For $L<\infty$ the inverse Laplacian in $\mathbb R^3$ has Newton kernel $1/(4\pi|x-z|)$. Define
$S=\sup_{x\in C}\int_C (4\pi|x-z|)^{-1}\,dz$.
At axial separation at most $r$, every $z$ in the integral satisfies $|x-z|\le\sqrt5\,r$. The contribution of this part is at most
$\int_0^{\sqrt5r} s\,ds=5r^2/2$. At axial separation $s>r$, the kernel is at most $1/(4\pi s)$ and each of the two horizontal slices has area at most $\pi r^2$. Therefore
\[
 S\le \tfrac52 r^2+\frac{2\pi r^2}{4\pi}\int_r^{2L}\frac{ds}{s}
   = r^2\left(\tfrac52+\tfrac12\log(2L/r)\right).
\]
Schur's test applies with the same bound to rows and columns by symmetry. For completeness, if $w\in L^2(C)$ is extended by zero, the quadratic form is
\[
 \int_{\mathbb R^3}\frac{|\widehat w(\xi)|^2}{|\xi|^2}\,d\xi
 =\iint_{C\times C}\frac{w(x)\cdot\overline{w(z)}}{4\pi|x-z|}\,dx\,dz
 \le S\|w\|_2^2 .
\]
For smooth compactly supported $w$ the identity follows from the Newton kernel or the heat-kernel representation of $(-\Delta)^{-1}$. For general $w$, approximate in $L^2(C)$ by $C_c^\infty(C)$ functions componentwise. The quadratic form on the right is continuous by Schur's test. On the left, convergence at $|\xi|<1$ follows from $L^1$ convergence on the finite-volume set $C$, uniform convergence of the Fourier transforms and the integrability of $|\xi|^{-2}$ in three dimensions. At $|\xi|\ge1$ use Plancherel. Thus
\[
 |\langle v,w\rangle|\le\|\,|\xi|\widehat v\|_2
                          \|\,|\xi|^{-1}\widehat w\|_2
 \le S^{1/2}\|\nabla v\|_2\|w\|_2 .
\]
Taking the supremum over unit $w\in L^2(C)$ proves \eqref{eq:capacity-aspect}. Since $L/r\ge1$, its bracket is at most $3[1+\log(L/r)]$. Likewise the bracket in \eqref{eq:capacity-mass} is at most $4[1+\log(E/m)]$. Taking the smaller bound proves \eqref{eq:capacity-cylinder}. The mass estimate alone covers $L=\infty$. Apply the result at almost every time. Replacing $E(t)$ by its upper bound $E_*$ can only increase the logarithmic factor. Integration gives \eqref{eq:residence}.
\end{proof}

The horizontal gradient also has an exact expression in terms of the spectral tail. For the same transverse plane let $H_K(v)=\|1_{\{|\xi_h|\ge K\}}\widehat v\|_2$. The layer integral $\int_0^{|\xi_h|}2K\,dK=|\xi_h|^2$ and Tonelli's theorem give
$\int_0^\infty 2K H_K(v)^2\,dK=\|\nabla_h v\|_2^2$.
At $k=m/(rE)$ the single measurement gives $H_k(v)\ge m/2$. Using only this threshold yields the lower bound $m^4/(4r^2E^2)$ for the squared horizontal gradient. Estimate~\eqref{eq:capacity-mass} improves its dependence on a small captured fraction by accounting for the entire intermediate band.

\begin{corollary}[Duration and shrinking radii]\label{cor:residence}
Let $r_0>0$, $0<m_0\le E_*$, and suppose $r(t)\le r_0$ and $m(t)\ge m_0$ almost everywhere on a measurable $A\subset I$. Then
\begin{equation}\label{eq:residence-duration}
 |A|\le D_I\frac{r_0^2}{m_0^2}\bigl[4+2\log(E_*/m_0)\bigr].
\end{equation}
Let $T$ be the finite right endpoint of $I$ and $\tau=T-t$. If $m(t)\ge c_0\tau^\gamma$ and $r(t)\le C_0\tau^\beta$ for almost every $t$ sufficiently close to $T$, with $c_0,C_0>0$ and $\gamma\ge0$, then
\begin{equation}\label{eq:residence-threshold}
 \beta<\gamma+\tfrac12 .
\end{equation}
\end{corollary}

\begin{proof}
At almost every $t\in A$, \eqref{eq:capacity-mass} bounds $m_0^2$ by $[4+2\log(E_*/m_0)]r_0^2\|\nabla u(t)\|_2^2$. Integrating gives \eqref{eq:residence-duration}. Under the power laws, take $0<\tau<\tau_0<1$ so the assumed bounds hold almost everywhere. Put $B=2+|\log(E_*/c_0)|$. The pointwise lower bound becomes
\[
 \|\nabla u(T-\tau)\|_2^2
 \ge \frac{c_0^2}{2C_0^2}
 \frac{\tau^{2\gamma-2\beta}}{B+\gamma\log(1/\tau)} .
\]
At $\beta=\gamma+1/2$ the integral of the last fraction between $\varepsilon$ and $\tau_0$ is
\[
 \begin{cases}
 B^{-1}\log(\tau_0/\varepsilon), &\gamma=0,\\[2mm]
 \displaystyle\gamma^{-1}\log\frac{B+\gamma\log(1/\varepsilon)}
                                      {B+\gamma\log(1/\tau_0)},&\gamma>0 .
 \end{cases}
\]
Each expression grows without bound as $\varepsilon\downarrow0$. For $\beta>\gamma+1/2$ the integrand is still larger on $(0,\tau_0)$. Both cases contradict finite $D_I$, proving \eqref{eq:residence-threshold}.
\end{proof}

The same observation also gives a rate for the Gevrey weight. Suppose $\delta=\beta-\gamma>0$ and $E_*>0$. On each observation time satisfying the power bounds and $\|u(t)\|_2\le E_*$, the transverse cutoff $m(t)/(r(t) E_*)$ is at least $k_0\tau^{-\delta}$, with $k_0=c_0/(C_0E_*)$. Equations~\eqref{eq:measurement-cutoff} and \eqref{eq:measurement-weight} imply
\begin{equation}\label{eq:powerlaw-gevrey}
 \|u(t)\|_{G_a^{s,\alpha}}\ge
 \tfrac12c_0 k_0^s\tau^{\gamma-s\delta}
 \exp\!\big(a k_0^\alpha\tau^{-\alpha\delta}\big).
\end{equation}
For a ceiling $M\tau^{-N}$ with $M>0$ and $a=a(t)\ge0$, this reads
\[
 0\le a(t)k_0^\alpha\tau^{-\alpha\delta}
 \le \log\frac{2M}{c_0 k_0^s}
      +(N+\gamma-s\delta)\log(1/\tau).
\]
If the observation times accumulate at $T$, this requires $N\ge s\delta-\gamma$. At equality it gives $a(t)=O(\tau^{\alpha\delta})$, and above the threshold it gives $a(t)=O(\tau^{\alpha\delta}\log(1/\tau))$. These implications apply along the measured times. Persistence almost everywhere near $T$ additionally forces $\delta<1/2$ by \eqref{eq:residence-threshold}.

\begin{proposition}[Sharp logarithmic loss for solenoidal fields]\label{prop:capsharp}
There exist smooth, compactly supported divergence-free fields $v_r$ and cylinders of radius $r\downarrow0$ and fixed axial half-length $1$ for which $m_r=\|v_r\|_{L^2(C_{r,1})}\asymp r$, $E_r=\|v_r\|_2\asymp1/\log(e/r)$, and
$\|\nabla v_r\|_2^2\asymp1/\log(e/r)$. Hence the power one of $\mathcal L$ in \eqref{eq:capacity-cylinder} is sharp on this class.
\end{proposition}

\begin{proof}
Let $b_r=\log(e/r)$, $\rho=|x_h|$, $q_r(\rho)=\log(e/\sqrt{r^2+\rho^2})$ and choose a smooth radial cutoff $\chi$ equal to one on $\rho\le1$ and supported on $\rho<2$. Set
\[
 \psi_r(x_h)=x_2\chi(\rho)q_r(\rho)/b_r,\qquad
 v_r(x)=g(x_3)\bigl(\partial_2\psi_r,-\partial_1\psi_r,0\bigr),
\]
where $g\in C_c^\infty((-1,1))$ is real and $\|g\|_2=1$. Equality of mixed derivatives gives $\nabla\cdot v_r=0$. On $\rho<r$ the difference $b_r-q_r$ belongs to $[0,\frac12\log 2]$ and
\[
 b_r\partial_2\psi_r=q_r-\frac{x_2^2}{r^2+\rho^2},
 \qquad b_r\partial_1\psi_r=-\frac{x_1x_2}{r^2+\rho^2}.
\]
Thus $|\nabla_h\psi_r|$ is bounded above and below by fixed positive constants there for small $r$, and $m_r\asymp r$. On the full support, $|\nabla_h\psi_r|\le C(1+|\log\rho|)/b_r$. This bound is square integrable in polar coordinates, while on a fixed sector around the $x_1$-axis of $1/4<\rho<1/2$ one has $\partial_2\psi_r\ge c/b_r$. These estimates give $E_r\asymp b_r^{-1}$.

The identities $\partial_iq_r=-x_i/(r^2+\rho^2)$ and $\partial_{ij}q_r=-\delta_{ij}/(r^2+\rho^2)+2x_i x_j/(r^2+\rho^2)^2$ imply $|D_h^2\psi_r|\le C/[b_r(r+\rho)]$. Derivatives of $\chi$ occur on $1\le\rho\le2$ and obey the same bound there. Consequently
\[
 \|\nabla_h v_r\|_2^2=\|D_h^2\psi_r\|_2^2
 \le \frac{C}{b_r^2}\int_0^2\frac{\rho\,d\rho}{(r+\rho)^2}\le C/b_r .
\]
Also $\|\partial_3 v_r\|_2^2=\|g'\|_2^2\|\nabla_h\psi_r\|_2^2=O(b_r^{-2})$.

The matching lower bound follows directly from the same field. On $\rho<1$,
\[
 \Delta_h\psi_r=-\frac{2x_2}{b_r(r^2+\rho^2)}
                         \left(1+\frac{r^2}{r^2+\rho^2}\right).
\]
In the fixed angular sectors $|x_2|\ge\rho/2$, $2r\le\rho\le1/2$, this gives $|\Delta_h\psi_r|\ge c/(b_r\rho)$. Since $|D_h^2\psi_r|^2\ge |\Delta_h\psi_r|^2/2$, integration yields
\[
 \|\nabla_h v_r\|_2^2\ge\frac{c}{b_r^2}\int_{2r}^{1/2}\frac{d\rho}{\rho}
 =\frac{c}{b_r^2}\log(1/(4r))\gtrsim b_r^{-1}.
\]
Finally $\log(E_r/m_r)=\log(1/r)-\log b_r+O(1)$ and $\log(L/r)=\log(1/r)$ for $L=1$. Thus $\mathcal L\asymp b_r$. Replacing $\mathcal L$ in \eqref{eq:capacity-cylinder} by any $\mathcal L^\theta$ with $\theta<1$ would bound $m_r^2\asymp r^2$ by at most $C r^2 b_r^{\theta-1}=o(r^2)$. This proves sharpness of the logarithmic order in the spatial inequality.
\end{proof}

\section{Velocity at earlier times on the same frequency range}\label{sec:transfer}

The frequency tail at an observation time can come from the earlier velocity, from direct forcing, or from the advective term. The heat equation quantifies how much of an earlier tail can persist. In the advective term, multiplication adds Fourier frequencies. Two velocity factors both confined to $|\pi_V\xi|<K/2$ cannot supply a mode in $Q_K$. Combining these facts gives a lower bound on a time average of the velocity that can participate in the transfer.

\begin{theorem}[Velocity required before a terminal observation]\label{thm:transfer}
Let $u$ be a finite-energy mild solution of the forced incompressible Navier--Stokes equations on $[s,t]$, with $u\in C([s,t];L^2)\cap L^2(s,t;L^\infty)$, $f\in L^1(s,t;L^2)$ and $s<t$. For the directional Fourier projection $Q_K$ of Section~\ref{sec:observation}, write $H_K(r)=\|Q_Ku(r)\|_2$. Let $h\le H_K(t)$ be a nonnegative certified lower bound. Define
\begin{align}
 w(r)&=e^{-\nu K^2(t-r)},\qquad
 \mathcal I_K(s,t)=\int_s^t w(r)\|Q_K\mathbb P f(r)\|_2\,dr,\nonumber\\
 R_K&=\big[h-w(s)H_K(s)-\mathcal I_K(s,t)\big]_+ .\label{eq:velocity-residual}
\end{align}
There is a constant $C_d$ depending only on the choice of a fixed smooth cutoff in $d=\dim V$ dimensions such that
\begin{equation}\label{eq:velocity-demand}
 \int_s^t w(r)\,\|u(r)\|_\infty^2 H_{K/4}(r)^2\,dr
 \ \ge\ \frac{\nu}{C_d^2} R_K^2 .
\end{equation}
In particular, with $\Delta=t-s$,
\begin{equation}\label{eq:velocity-demand-sup}
 \operatorname*{ess\,sup}_{s<r<t}\|u(r)\|_\infty H_{K/4}(r)
 \ \ge\ \frac{\nu K R_K}{C_d\sqrt{1-e^{-\nu K^2\Delta}}}.
\end{equation}
\end{theorem}

\begin{proof}
Choose a real even function $0\le\chi\le1$ in $C_c^\infty(B^d_{1/2})$ equal to one on $B^d_{1/4}$. For orthonormal coordinates on $V$, define $v$ by
$\widehat v(\xi)=\chi(\pi_V\xi/K)\widehat u(\xi)$.
Its convolution kernel in $V$ is $K^d\kappa(Ky)$, where
$\kappa(y)=(2\pi)^{-d}\int_V e^{iy\cdot\eta}\chi(\eta)\,d\eta$.
Thus $c_d=\|\kappa\|_{L^1(V)}$ is independent of $K$. Young's inequality on each slice and Plancherel in the full space give
\[
 \|v(r)\|_\infty\le c_d\|u(r)\|_\infty,\qquad
 \|u(r)-v(r)\|_2^2
 =\int |1-\chi(\pi_V\xi/K)|^2|\widehat u(\xi,r)|^2\,d\xi
 \le H_{K/4}(r)^2 .
\]
For almost every fixed $z\in V^\perp$, the partial Fourier transform of $v(\cdot,z)$ is supported in $K\operatorname{supp}\chi$. The partial transform of a product of two components is therefore supported in the sum of these two compact sets, which lies inside $B_K^d$. This follows from the convolution formula on $L^2$ factors of compact Fourier support. Hence $Q_K(v\otimes v)=0$. Writing
\[
 B=u\otimes u-v\otimes v=(u-v)\otimes u+v\otimes(u-v)
\]
and using the Frobenius norm on tensors yields
\begin{equation}\label{eq:mild-stress}
 \|B(r)\|_2\le (1+c_d)\|u(r)\|_\infty H_{K/4}(r).
\end{equation}
The time integral of the square is finite by the assumed $L^2_tL^\infty_x$ bound and continuity of $u$ into $L^2_x$.

Let $S(\tau)=e^{\nu\tau\Delta_x}$ for $\tau\ge0$.
On the range of $Q_K$ one has $|\xi|\ge K$, so
$\|S(t-r)Q_Kg\|_2\le w(r)\|Q_Kg\|_2$.
The initial and forcing terms of the projected mild equation are consequently bounded by $w(s)H_K(s)$ and $\mathcal I_K(s,t)$. To treat the nonlinear integral up to its upper endpoint, consider a subinterval $J\subset[s,t)$ separated from $t$ and set
\[
 N_J=\int_J S(t-r)Q_K\mathbb P\,\nabla\cdot B(r)\,dr .
\]
This integral exists in $L^2_x$ because the differentiated heat multiplier is bounded uniformly when $t-r$ stays positive. For $\phi=Q_K\phi$ with $\|\phi\|_2=1$, self-adjointness of the multipliers and integration by parts give
\[
 \langle N_J,\phi\rangle
 =-\int_J\langle B(r),\nabla S(t-r)\mathbb P\phi\rangle\,dr .
\]
On writing $\tau=t-r$ and using Tonelli and Plancherel, the norm of the dual factor is
\begin{align*}
 &\int_s^t w(r)^{-1}
       \|\nabla S(t-r)\mathbb P\phi\|_2^2\,dr \\
 &=\int_{|\pi_V\xi|\ge K}
   |\mathbb P_\xi\widehat\phi(\xi)|^2
   |\xi|^2\int_0^{t-s}e^{-\nu(2|\xi|^2-K^2)\tau}\,d\tau\,d\xi\\
 &\le\int_{|\pi_V\xi|\ge K}
  \frac{|\xi|^2\big(1-e^{-\nu(2|\xi|^2-K^2)(t-s)}\big)}
       {\nu(2|\xi|^2-K^2)}
   |\widehat\phi(\xi)|^2\,d\xi
 \le\nu^{-1}.
\end{align*}
The last inequality uses $2|\xi|^2-K^2\ge|\xi|^2$. Weighted Cauchy--Schwarz and duality on $\operatorname{Ran}Q_K$ now imply
\[
 \|N_J\|_2\le\nu^{-1/2}
       \left(\int_J w(r)\|B(r)\|_2^2\,dr\right)^{1/2}.
\]
For $J=[t-\epsilon,t-\epsilon']$, $0<\epsilon'<\epsilon$, the right side tends to zero uniformly in $\epsilon'$ as $\epsilon\downarrow0$. The truncated integrals $N_{[s,t-\epsilon]}$ converge in $L^2$ to a limit $N$. Testing first against functions with bounded Fourier support and then using their density identifies $N$ with the projected nonlinear term in the mild formula. This yields at $t$
\[
 Q_Ku(t)=S(t-s)Q_Ku(s)
  +\int_s^t S(t-r)Q_K\mathbb P f(r)\,dr-N.
\]
Taking norms and using \eqref{eq:mild-stress} gives
\[
 h\le w(s)H_K(s)+\mathcal I_K(s,t)
       +\frac{1+c_d}{\sqrt\nu}
       \left(\int_s^t w(r)\|u(r)\|_\infty^2 H_{K/4}(r)^2\,dr\right)^{1/2}.
\]
Taking the positive part of the difference gives \eqref{eq:velocity-demand} with $C_d=1+c_d$. Finally, setting $\Delta=t-s$ and $W=\int_s^t w(r)\,dr=(1-e^{-\nu K^2\Delta})/(\nu K^2)$ bounds the integral on the left of \eqref{eq:velocity-demand} above by $W$ times the square of the indicated essential supremum. Solving for that supremum gives \eqref{eq:velocity-demand-sup}.
\end{proof}

\begin{corollary}[A forcing alternative on an explicit time interval]\label{cor:velocity-window}
Suppose the observation at $t$ certifies $H_K(t)\ge h>0$, and $\|u(r)\|_2\le E$ throughout the interval under consideration. Assume the solution of Theorem~\ref{thm:transfer} is available back to $s=t-\Delta_K$, where
\[
 \Delta_K=\frac{1}{\nu K^2}\log\frac{4E}{h}.
\]
Then the force or the preceding velocity satisfies at least one of the bounds
\begin{align}
 \mathcal I_K(s,t)&>h/4,\label{eq:precursor-force}\\
 \operatorname*{ess\,sup}_{s<r<t}\|u(r)\|_\infty H_{K/4}(r)
 &\ge \frac{\nu K h}{2C_d}.\label{eq:precursor-velocity}
\end{align}
If $Q_K\mathbb P f=0$ almost everywhere on the interval, \eqref{eq:precursor-velocity} follows from the terminal measurement alone and the energy bound. Under the same force condition one also has
$\operatorname*{ess\,sup}_{s<r<t}\|u(r)\|_\infty\ge \nu K h/(2C_d E)$.
\end{corollary}

\begin{proof}
Here $e^{-\nu K^2\Delta_K}=h/(4E)$ and $H_K(s)\le E$, whence $w(s)H_K(s)\le h/4$. If $\mathcal I_K(s,t)\le h/4$, then $R_K\ge h/2$ in \eqref{eq:velocity-residual}. Apply \eqref{eq:velocity-demand-sup}, and use $H_{K/4}(r)\le E$ for the last assertion.
\end{proof}

For a cross-sectional observation, one can take $K=K_*$ and $h=m/2$ in Corollary~\ref{cor:velocity-window}. The logarithm measures the time required for viscosity to attenuate an earlier tail of unknown size, bounded by $E$, to a specified fraction of the observed one. The integrated inequality \eqref{eq:velocity-demand} also limits how briefly the preceding velocity can be active. For example, suppose $\|u\|_{L^\infty(s,t;L^\infty)}\le U$, $\sup_{[s,t]}\|u(r)\|_2\le E$ and $R_K>0$. Put $W=\int_s^t w(r)\,dr$ and $A=\sqrt{\nu/W}\,R_K/C_d$. For any $0<\lambda<1$, the set
\[
 J_\lambda=\{r\in(s,t):\ \|u(r)\|_\infty H_{K/4}(r)\ge\lambda A\}
\]
has time measure at least $W(1-\lambda^2)A^2/(UE)^2$. Indeed the weighted integral in \eqref{eq:velocity-demand} is at least $WA^2$, whereas its contributions from the complement and from $J_\lambda$ total at most $W\lambda^2 A^2+(UE)^2|J_\lambda|$. Thus the measurement gives both an amplitude threshold and a lower bound on the time spent above a prescribed fraction of it.

\subsection{Tail generation in a smooth unforced flow}\label{sec:packet-example}

One can realize a positive residual $R_K$ in Theorem~\ref{thm:transfer} by nonlinear evolution from an initially empty tail. We give an example for every $V$. Set $K=\nu=1$ and choose an orthonormal frame with $e_1\in V$. In this frame take
\[
 p=(2/3,1/4,0),\qquad q=(2/3,-1/4,0),\qquad
 A=(-1/4,2/3,0),\qquad B=e_3.
\]
Both $p$ and $q$ have length less than one, while $k=p+q=(4/3)e_1$ satisfies $|\pi_Vk|>1$. Write $\mathbb P_\xi=I-\xi\otimes\xi/|\xi|^2$ and let $\psi_\epsilon$ be a nonzero real, nonnegative, even smooth bump supported in the ball of radius $\epsilon$ about the origin. Specify the initial velocity by
\[
 \widehat u_0(\xi)=\sum_{\sigma=\pm1}\mathbb P_\xi
 \big[A\psi_\epsilon(\xi-\sigma p)+B\psi_\epsilon(\xi-\sigma q)\big].
\]

The projections are smooth near $\pm p,\pm q$. For sufficiently small $\epsilon$ the four supports in this formula avoid zero, are disjoint, and lie in the unit ball. Since $\widehat u_0$ is real and even and $\xi\cdot\widehat u_0(\xi)=0$, the inverse transform is a real solenoidal Schwartz field. In the unitary convention the projected quadratic term $G=\mathbb P((u_0\cdot\nabla)u_0)$ has Fourier transform
\[
 \widehat G(\xi)=\frac{i}{(2\pi)^{3/2}}\mathbb P_\xi
     \int_{\mathbb R^3}
       [\widehat u_0(\eta)\cdot(\xi-\eta)]\widehat u_0(\xi-\eta)\,d\eta .
\]
At $k$ the only contributing pairs of centres are $(p,q)$ and $(q,p)$. Indeed all other sums of two elements of $\{p,q,-p,-q\}$ have positive distance from $k$. Put
$A_\zeta=\mathbb P_{p+\zeta}A$ and $B_\zeta=\mathbb P_{q-\zeta}B$.
In the first integral take $\eta=p+\zeta$, in the second $\eta=q-\zeta$. Evenness of the bump yields
\begin{align*}
 \widehat G(k)&=\frac{i}{(2\pi)^{3/2}}
       \int_{|\zeta|<\epsilon}\psi_\epsilon(\zeta)^2\,M(\zeta)\,d\zeta,\\
 M(\zeta)&=\mathbb P_k
   \big[(A_\zeta\cdot(q-\zeta))B_\zeta
          +(B_\zeta\cdot(p+\zeta))A_\zeta\big].
\end{align*}
At $\zeta=0$, $A\cdot p=B\cdot q=B\cdot p=0$, $A\cdot q=-1/3$, and $\mathbb P_ke_3=e_3$. Thus $e_3\cdot M(0)=-1/3$. Continuity allows $\epsilon$ to be chosen with $e_3\cdot M(\zeta)\le-1/6$ on the support. In particular
\[
 |e_3\cdot\widehat G(k)|\ge
   \frac{\|\psi_\epsilon\|_2^2}{6(2\pi)^{3/2}}>0 .
\]
Both $\widehat G$ and $\xi\mapsto|\pi_V\xi|$ are continuous near $k$, where $|\pi_Vk|=4/3$. A neighbourhood of positive measure contributes to $c=\|Q_1G\|_2>0$.

The local smooth unforced solution for this datum \cite{FujitaKato1964,Kato1984} is differentiable into $L^2$ at zero, with derivative $\Delta_x u_0-G$ at viscosity one. Applying the bounded operator $Q_1$ to the first-order expansion gives
\[
 Q_1u(t)=Q_1u_0+tQ_1(\Delta_xu_0-G)+o_{L^2}(t)
        =-tQ_1G+o_{L^2}(t).
\]
The reverse triangle inequality implies $|H_1(t)-ct|=o(t)$. Since $H_1(0)=0$ and $f=0$, taking $s=0$ and $h=H_1(t)$ in \eqref{eq:velocity-residual} gives $R_1=H_1(t)>0$ for all sufficiently small positive $t$.

For general $K,\nu>0$, denote the unit-viscosity pressure by $p_{\rm fl}$. The scaled fields are
\[
 u_{K,\nu}(x,r)=\nu K\,u(Kx,\nu K^2r),\qquad
 p_{K,\nu}(x,r)=\nu^2 K^2 p_{\rm fl}(Kx,\nu K^2r).
\]
In the momentum equation the time derivative, advective term, viscous term with viscosity $\nu$, and pressure gradient all acquire the same factor $\nu^2 K^3$. The Fourier transform of the scaled velocity is $\nu K^{-2}\widehat u(\xi/K,\nu K^2r)$. Consequently for $b>0$,
\[
 H_{bK}(u_{K,\nu}(r))=\nu K^{-1/2}H_b(u(\nu K^2r)),
 \qquad \|u_{K,\nu}(r)\|_\infty=\nu K\|u(\nu K^2r)\|_\infty .
\]
With $r=t_0/(\nu K^2)$ and $t_0>0$ fixed and small, both the product in \eqref{eq:velocity-demand-sup} and $\nu K H_K(u_{K,\nu}(r))$ scale as $\nu^2K^{1/2}$. This realizes the displayed scaling along smooth solutions. Their ratio may depend on the initial packet and on $t_0$.

\section{What a velocity maximum implies}\label{sec:peak}

A velocity maximum and a kinetic-energy bound are sometimes the only spatial information available. They already determine a minimum frequency scale for estimating the Gevrey norm. A directional measurement supplies additional information about the orientation and extent of the region.

\begin{proposition}[Velocity amplitude and kinetic energy]\label{prop:peak}
Let $s>3/2$, $0<\alpha\le1$, $a\ge0$ and $0<E<\infty$. Suppose that $v\in L^2(\mathbb R^3)\cap L^\infty(\mathbb R^3)$ satisfies $\|v\|_2\le E$ and $U=\|v\|_\infty>0$. Set $b=(3\pi^2/2)^{1/3}$ and $R=b(U/E)^{2/3}$. Then
\begin{equation}\label{eq:amplitude-bound}
  \|v\|_{G_a^{s,\alpha}}\geq
  \pi\sqrt{\frac{2s-3}{2}}\,U R^{s-3/2}\exp(aR^\alpha).
\end{equation}
The left-hand side may take the extended value $+\infty$.
\end{proposition}

\begin{proof}
Suppose the weighted norm is finite. Cauchy--Schwarz and $s>3/2$ give $\widehat v\in L^1$, so Fourier inversion provides a continuous representative. Split the integral into $|\xi|\le R$ and $|\xi|>R$. The low-frequency term is bounded at each $x$ by
\[
 (2\pi)^{-3/2}|B_R^3|^{1/2}\|\widehat v\|_2
 \le C_0ER^{3/2},\qquad
 C_0=(2\pi)^{-3/2}\sqrt{4\pi/3}=\frac1{\pi\sqrt6}.
\]
The choice $b=(2C_0)^{-2/3}$ makes this upper bound exactly $U/2$. For the high-frequency term, insert the weight from \eqref{eq:Gdef} and apply Cauchy--Schwarz. Its norm at each point is at most
\begin{align*}
 &(2\pi)^{-3/2}\|v\|_{G_a^{s,\alpha}}
   \left(\int_{|\xi|>R}(1+|\xi|^2)^{-s}e^{-2a|\xi|^\alpha}\,d\xi\right)^{1/2}\\
 &\quad\le (2\pi)^{-3/2}\|v\|_{G_a^{s,\alpha}} e^{-aR^\alpha}
   \left(4\pi\int_R^\infty\rho^{2-2s}\,d\rho\right)^{1/2}
 =\frac{\|v\|_{G_a^{s,\alpha}} e^{-aR^\alpha}R^{3/2-s}}
        {\pi\sqrt{2(2s-3)}} .
\end{align*}
This radial bound holds for every $R>0$. Taking the essential supremum in the split inversion formula shows that the last expression is at least $U/2$. Rearrangement yields \eqref{eq:amplitude-bound}.
\end{proof}

To check the power $2/3$, choose a nonzero real solenoidal Schwartz field $w$ supported in Fourier space in $1\le|\xi|\le2$, and let $v_L(x)=L^{-3/2}w(x/L)$ for $0<L<1$. Its $L^2$ norm is $\|w\|_2$, while its maximum is $L^{-3/2}\|w\|_\infty$. On substituting $\eta=L\xi$ in the Fourier norm one obtains
\[
 \|v_L\|_{G_a^{s,\alpha}}^2=\int_{1\le|\eta|\le2}
   (1+L^{-2}|\eta|^2)^s
   e^{2aL^{-\alpha}|\eta|^\alpha}|\widehat w(\eta)|^2\,d\eta.
\]
Thus $L^{-s}e^{aL^{-\alpha}}\|w\|_2\le\|v_L\|_{G_a^{s,\alpha}}
 \le 5^{s/2}L^{-s}e^{2^\alpha aL^{-\alpha}}\|w\|_2$.
The selected wavenumber varies as $L^{-1}$. Any exponent larger than $2/3$ on $U/E$ would require a wavenumber growing faster than $L^{-1}$. For fixed $a>0$ the associated exponential lower bound would exceed the last upper bound as $L\downarrow0$.

\subsection{An example from a reported velocity asymptotic}
The OpenAI preprint reports, for its full velocity at unit viscosity, a uniform energy bound in (10.13) and the pointwise asymptotic (10.21) near $t=1$ \cite{OpenAI2026}. With $\tau=1-t$, the latter gives $\|u(1-\tau)\|_\infty\geq c\tau^{-A}$ for small $\tau$, where $A=1/2+h$ for the fixed $h\in(0,1/100)$ selected in their Theorem~3.1. For $s>3/2$, $a\ge0$ and $0<\alpha\le1$, any field satisfying these two estimates obeys
\begin{equation}\label{eq:amplitude-example}
 \|u(1-\tau)\|_{G_a^{s,\alpha}}
 \geq c_1\tau^{-2sA/3}
       \exp\!\left(c_2 a\tau^{-2\alpha A/3}\right).
\end{equation}

Indeed, take $E$ to be the uniform upper bound for the spatial $L^2$ norm and $U=\|u(1-\tau)\|_\infty$. The assumed bound on $U$ gives $R\ge c\tau^{-2A/3}$, while
\[
 U R^{s-3/2}\ge c'\tau^{-A-(2A/3)(s-3/2)}
 =c'\tau^{-2sA/3}.
\]
Substitution in \eqref{eq:amplitude-bound} proves \eqref{eq:amplitude-example} with $c_1,c_2>0$ independent of $a$ and $\tau$. Write $p=2sA/3$ and $q=2\alpha A/3$. If $a=a(\tau)\ge0$ and $\|u(1-\tau)\|_{G_{a(\tau)}^{s,\alpha}}\le M\tau^{-N}$, division by $c_1\tau^{-p}$ and a logarithm give
\[
 0\le c_2 a(\tau)\tau^{-q}
 \le \log(M/c_1)+(N-p)\log(1/\tau).
\]
For $N<p$, the right-hand side becomes negative as $\tau\downarrow0$. Hence $N\ge p$ is necessary. At $N=p$ the necessary bound is $a(\tau)=O(\tau^q)$, and for $N>p$ it is $a(\tau)=O(\tau^q\log(1/\tau))$. This application uses the energy and pointwise velocity bounds alone. In the particular reported example the nonzero spatial field is compactly supported. For $\alpha=1$ and $a>0$, a finite norm would allow holomorphic extension to each tube $|\operatorname{Im}x|<b<a$ by absolute convergence of Fourier inversion. Real analyticity would then force a component vanishing outside the supporting compact set to vanish identically. Thus for that field the finite-norm question at positive $a$ concerns $0<\alpha<1$. A stronger lower bound derived from a nominal radial width would require an additional estimate on the full field, for example on the energy carried inside a cylinder of that width.

A related question concerns the force itself. Constantin, Ignatova and Vicol \cite{ConstantinIgnatovaVicol2026} prove regularity at a putative singular point when the force is spatially real analytic under their uniformity hypotheses, the velocity is exactly axisymmetric in a shrinking core and its angular mean obeys specified anisotropic Type~II bounds. Their result uses the local structure of the equation. Here the force enters the transfer estimate through $Q_K\mathbb P f$, which can be bounded at each wavenumber without assigning a Gevrey order to the force.

\subsection{Scope of the earlier fixed-radius growth claim}
For $a>0$ and $\sigma>1$, the space $H^1_{a,\sigma}$ in \cite{DiazPalencia2025} equals $G_a^{1,1/\sigma}$. Theorem~1 of that paper claims global existence and the exponential estimate (4) for arbitrary divergence-free initial data in this space and continuous divergence-free forcing with $\|f(t)\|_{H^1_{a,\sigma}}\leq M e^{\gamma t}$. Its proof in Section~3, p.~7, obtains a differential inequality for $y=\|u\|_{H^1_{a,\sigma}}^2$ with a positive quadratic term and replaces $y^2$ by $Yy$. This replacement requires an independent bound $\sup y\leq Y$ over the interval of interest. The proof supplies no such bound. For example, $y'=c y^2$ with $c>0$ and $y(0)=y_0>0$ has the solution $y(t)=y_0/(1-cy_0 t)$. A linear Gronwall estimate obtained after assuming a bound for $y$ therefore leaves the arbitrary-data global conclusion unproved.

To see the relevance of that gap to the unforced problem, let the initial velocity be smooth, divergence free and in $H^m$, $m>5/2$. At a positive time $t_0$ within the local strong solution, the usual positive-time analytic smoothing gives an exponential Fourier weight, say $e^{b|D|}u(t_0)\in L^2$ for some $b>0$ \cite{GrujicKukavica1998,BaeBiswasTadmor2012}. For $\sigma>1$ the exponent $1/\sigma$ is strictly smaller than one, so for every fixed $a>0$ the function $\langle\rho\rangle e^{a\rho^{1/\sigma}-b\rho}$ of $\rho\ge0$ is bounded. Consequently
\[
 \|u(t_0)\|_{G_a^{1,1/\sigma}}
 \le \sup_{\rho\ge0}\big[\langle\rho\rangle
          e^{a\rho^{1/\sigma}-b\rho}\big]\,
          \|e^{b|D|}u(t_0)\|_2<\infty .
\]
The asserted arbitrary-data global result would apply after restarting at $t_0$ with zero force. Its positive fixed-radius bound would control every finite Sobolev norm on bounded time intervals, because each polynomial weight is dominated by $e^{a\rho^{1/\sigma}}$. Local strong uniqueness would identify this global continuation with the original solution on their common interval. The estimates in this article use only the solution on the interval specified in their hypotheses.

\section{Numerical tests of the estimates}\label{sec:numerics}
Three computations address different parts of the analysis. The first compares a Gevrey lower bound with the full weighted spectrum on $\mathbb R^3$. The second extracts the coefficient of the logarithmic dissipation law for a compact solenoidal field. The third follows a nonlinear transfer event from an initially empty directional tail. The quadratures and Fourier transforms were evaluated in double precision with NumPy and SciPy \cite{Virtanen2020}. The numerical values and the scripts used to generate them accompany the article.

\subsection{Spatial observation and the Gevrey norm of a Gaussian vortex}
Take $U(x)=\pi^{-3/4}(-x_2,x_1,0)e^{-|x|^2/2}$, $u_\ell(x)=\ell^{-3/2}U(x/\ell)$ and $V=\{x_3=0\}$. This is a solenoidal field with $\|u_\ell\|_2=1$. Use the infinite cylinder $|x_h|<q\ell$ with $q=3/2$. Integration in polar coordinates gives
\begin{equation}\label{eq:num-gaussian-tail}
 m^2=2\int_0^q v^3e^{-v^2}\,dv=1-(1+q^2)e^{-q^2},\qquad
 H_K^2=2\int_{\ell K}^\infty v^3e^{-v^2}\,dv
       =(1+(\ell K)^2)e^{-(\ell K)^2}.
\end{equation}
Indeed the unitary Fourier transform of $U$ is $-i\pi^{-3/4}(-\xi_2,\xi_1,0)e^{-|\xi|^2/2}$, so the physical and spectral integrals have the same radial density. This example tests the dependence on spatial width and on the captured energy fraction without spatial truncation of the velocity.

Set $a=1/8$, $s=\alpha=1$ and $K=m/(q\ell)$. Writing $p=\ell|\xi|$ and $c=a/\ell$, integrate the angular factor $\sin^2\theta$ over the sphere to obtain
\[
 G^2:=\|u_\ell\|_{G_a^{1,1}}^2
 =\frac{8}{3\sqrt\pi}\int_0^\infty p^4(1+p^2/\ell^2)e^{-p^2+2cp}\,dp .
\]
An independent reference value follows from $J_n(c)=\int_0^\infty p^ne^{-p^2+2cp}\,dp$. Completing the square gives $J_0=\frac{\sqrt\pi}{2}e^{c^2}(1+\operatorname{erf}c)$. Integration by parts gives $J_1=cJ_0+1/2$ and $J_n=cJ_{n-1}+\frac{n-1}{2}J_{n-2}$ for $n\ge2$. Thus the integral for $G^2$ equals $8(J_4+\ell^{-2}J_6)/(3\sqrt\pi)$.

\begin{table}[htbp]\centering\small
\caption{Gaussian vortex with fixed measured fraction $m^2=0.6574525$ (rounded). The analytical lower bound is $B=(m/2)\sqrt{1+K^2}\,e^{aK}$. The columns $H_K$ and $G$ are evaluated by quadrature.}\label{tab:gaussian}
\begin{tabular}{@{}r r r r r@{}}\hline
$\ell$ & $K$ & $H_K$ & $B$ & $G$\\\hline
1     &0.540556 &0.982233 &0.493074 &2.328873\\
1/2   &1.081113 &0.982233 &0.683443 &5.255551\\
1/4   &2.162225 &0.982233 &1.265534 &16.76510\\
1/8   &4.324450 &0.982233 &3.089623 &100.2992\\
1/16  &8.648901 &0.982233 &10.40562 &2934.184\\\hline
\end{tabular}
\end{table}

For the quadrature we integrated the axial Gaussian on $[-10,10]$, the transverse tail up to $v=12$, and the Gevrey integrand up to $p=12+c$. Comparisons with the formulae above therefore include both finite integration limits and quadrature error. Across the five widths the largest relative discrepancies with orders 16, 32, 64 and 128 were, respectively, $1.94\times10^{-1}$, $1.06\times10^{-4}$, $2.56\times10^{-15}$ and $4.12\times10^{-14}$. The computed tail is independent of $\ell$ because the dimensionless cutoff $\ell K=m/q$ is fixed. At the smallest width, the observed cylinder certifies $G\ge10.4056$ while the weighted norm is about $2934.18$. The difference is explained by the exponential weight at wavenumbers above the guaranteed cutoff, where the measurement only specifies a lower bound on the integrated tail.

Keeping the field fixed at $\ell=1/4$ and changing the measuring radius separates geometry from the Gevrey norm. At $q=0.5,1.5,3$, respectively, the measured energy fractions were $0.026499$, $0.657453$ and $0.998766$. The inferred cutoffs were $1.302282$, $2.162225$ and $1.332510$. The widest cylinder captures almost all the energy, yet the factor $1/(q\ell)$ lowers the wavenumber it can certify. The actual weighted norm remains $16.76510$ throughout this radius sweep.

\subsection{Quadrature test of the logarithmic dissipation law}\label{sec:numerical-cylinder}
Proposition~\ref{prop:capsharp} gives compact solenoidal fields whose squared gradient norm is of order $1/b$, where $b=\log(e/r)$. The limit is logarithmically slow. To distinguish it from a transient power law, we compute the local norm $m$, the total norm $E$ and the full squared gradient norm $G^2=\|\nabla v_r\|_2^2$ using the exact transverse and axial geometry. These are evaluations of the explicit fields in Proposition~\ref{prop:capsharp} on $\mathbb R^3$.

Set $R=15/8$, $a_0=3/4$, and $S(x)=1/(1+\exp(-1/x+1/(1-x)))$ for $0<x<1$. Define $\chi(\rho)=1$ for $\rho\le1$, $\chi(\rho)=S((\rho-1)/(R-1))$ for $1<\rho<R$, and $\chi(\rho)=0$ for $\rho\ge R$. The axial factor $g$ is the $L^2$-normalization of $\exp[-1/(1-(z/a_0)^2)]$ on $|z|<a_0$, extended by zero. Both cutoffs are smooth and their supports meet the assumptions of the proposition. Write
\[
 F(\rho)=\chi(\rho)\log\!\frac{e}{\sqrt{r^2+\rho^2}},\qquad
 D=\rho\partial_\rho,\qquad
 I_F(h)=\int_0^h \rho\big[(F+DF)^2+F^2\big]d\rho .
\]
In polar coordinates $b\psi_r=\rho F\sin\theta$. Angular integration of its squared gradient gives $b^2 m^2=\pi I_F(r)$ and $b^2 E^2=\pi I_F(R)$. The norm of the axial derivative is $\|g'\|_2^2 E^2$. Plancherel's identity $\|\nabla_h^2\psi_r\|_2=\|\Delta_h\psi_r\|_2$ gives the remaining contribution below.
\begin{equation}\label{eq:num-capacity-gradient}
 b^2 G^2=\pi\int_0^R (D^2F+2DF)^2\frac{d\rho}{\rho}
                 +\|g'\|_2^2 b^2E^2 .
\end{equation}

Two exact calculations provide checks independent of quadrature. Substituting $y=\rho/r$ in $I_F(r)$ and then $t=1+y^2$ gives
\[
 \frac{m^2}{\pi r^2}
 =1-\frac{\log2}{b}+\frac{3/4-\log2+(\log2)^2/4}{b^2}.
\]
For $0<\rho<1$, put $q=\rho^2/(r^2+\rho^2)$ and $q_1=1/(1+r^2)$. Here $DF=-q$, $D^2F=-2q(1-q)$ and $dq=2q(1-q)d\rho/\rho$. Thus the radial integral in \eqref{eq:num-capacity-gradient} restricted to $(0,1)$ is
\[
 2\int_0^{q_1}\frac{q(2-q)^2}{1-q}\,dq
 =-\tfrac23 q_1^3+3q_1^2-2q_1-2\log(1-q_1)
 =4\log(1/r)+\tfrac13+O(r^2).
\]
On $[1,R]$, $F$ converges in $C^2$ as $r\downarrow0$. Also $I_F(R)$ converges by dominated convergence, since $|F|+|DF|\le C(1+|\log\rho|)$ on the support. It follows that $b^2G^2-4\pi\log(1/r)$ has a finite limit. Consequently $m/r\to\sqrt\pi$, $bG^2\to4\pi$ and $m^2/(r^2bG^2)\to1/4$. In particular the last column of Table~\ref{tab:num-capacity} has a specified limiting value.

\begin{table}[htbp]\centering\small
\caption{Compact solenoidal fields at $r=10^{-n}$. Here $G^2$ includes the axial derivative. The fixed cutoffs contribute a finite offset in $b^2G^2$ and lead to slow convergence of $bG^2$.}\label{tab:num-capacity}
\begin{tabular}{@{}rccccc@{}}
\hline
$n$ & $m/r$ & $E$ & $G^2$ & $bG^2$ & $m^2/(r^2 bG^2)$\\
\hline
1  & 1.591605 & 1.117500 & 27.285645 & 90.11316 & 0.028111\\
3  & 1.695615 & 0.470785 &  5.726553 & 45.28418 & 0.063490\\
6  & 1.731227 & 0.251281 &  2.026895 & 30.02948 & 0.099807\\
12 & 1.751061 & 0.130029 &  0.754527 & 21.60289 & 0.141935\\
24 & 1.761552 & 0.066170 &  0.305089 & 17.16494 & 0.180779\\
48 & 1.766950 & 0.033382 &  0.133480 & 14.88627 & 0.209731\\
96 & 1.769688 & 0.016766 &  0.061840 & 13.73155 & 0.228073\\
\hline
\end{tabular}
\end{table}

We evaluated the core with the coordinate $\rho/r$, used Gauss--Legendre panels of length at most one in $\log\rho$ between $r$ and $1$, and integrated the outer transition in $\log\rho$. Increasing the quadrature order from 64 to 128 changed $m,E,G^2$ by less than $2.1\times10^{-13}$ in relative value over the seven radii. As a cross-check, adaptive Gauss--Kronrod integration on dyadic physical-radius panels used the angular integral of the actual polar Hessian, with integrand $(D^2F+DF)^2+3(DF)^2$ in place of $(D^2F+2DF)^2$ in \eqref{eq:num-capacity-gradient}. The largest relative difference was $6.8\times10^{-15}$, and the relative difference from the closed formula for $m$ was at most $2.3\times10^{-16}$. These figures measure agreement between floating-point computations. At $n=96$, $bG^2$ still exceeds $4\pi$ by about $9.3\%$. The secant slope of $b^2G^2$ against $\log(1/r)$ between $n=12$ and $n=24$ is $12.56637061$, in agreement with the exact coefficient $4\pi$.

\subsection{Nonlinear transfer from two Fourier packets}\label{sec:numerical-packets}
We tested the initially empty tail in Section~\ref{sec:packet-example} using its stated centres and polarizations, with $V=\operatorname{span}(e_1)$ and $K=\nu=1$. In the four translated packets we used the real radial function
\[
 \psi_\epsilon(z)=
 \begin{cases}
 \exp\!\big(1-(1-|z|^2/\epsilon^2)^{-1}\big), &|z|<\epsilon,\\
 0,& |z|\ge\epsilon ,
 \end{cases}
 \qquad \epsilon=1/8,
\]
and normalized the resulting field to $\|u_0\|_2=1$. Its Fourier support has $|\xi_1|<1$. Positivity of the initial slope can be checked at this specified packet width. For $|\eta|\le1/8$ set $P=p+\eta$, $S=q-\eta$, $v=\mathbb P_P A$ and $w=\mathbb P_S e_3$. In the coordinates of Section~\ref{sec:packet-example}, $|P|,|S|>1/2$, $|A|<3/4$, and $A\cdot p=0$. The formula for the projection gives
\[
 |v_1+1/4|\le3/16,\quad |v_3|\le3/64,\quad
 w_3\ge15/16,\quad |w_1|\le1/4 .
\]
For instance $|v_3|=|(A\cdot\eta)P_3|/|P|^2\le(3/4)(1/8)^2/(1/2)^2$. The third component of the real interaction coefficient at $k=P+S=(4/3)e_1$, after removing the common factor $i$ in the transform of advection, equals $(4/3)(v_1w_3+w_1v_3)\le-1/16$. The two factors of the bump in the convolution give $\psi_\epsilon(\eta)^2$, so this component has nonzero integral.

The continuum prediction is $H_1(t)=ct+o(t)$, where $c=\|Q_1N(u_0)\|_2$ and $N(u)=-\mathbb P\nabla\cdot(u\otimes u)$. We first computed $c$ by direct quadrature of the whole-space convolution in the unitary Fourier convention.
\[
 \widehat{N(u_0)}(\xi)=
 \frac{-i}{(2\pi)^{3/2}}\mathbb P_\xi
 \int_{\mathbb R^3} (\xi\cdot\widehat u_0(\eta))
                       \widehat u_0(\xi-\eta)\,d\eta .
\]
The initial quadratic term in the high band receives contributions centred at $2p,p+q,2q$ and their reflections. Their support interiors are disjoint for this bump radius. On the lattice of mesh $h=1/N$ we normalized by the lattice Plancherel sum, computed the linear convolutions using zero padding, and summed their squared moduli with weight $h^3$. The convolution integrand is smooth on a common compact support, and the high-frequency clusters stay a positive distance from both the origin and $|\xi_1|=1$. Uniform continuity gives uniform convergence of the inner lattice sums on these clusters. The outer Riemann sum for the squared modulus and the discrete initial normalization then yield $c_h\to c$. As an independent check at $N=24$, a direct sum over all ordered pairs of nonzero input modes gave $0.000396615796238293$ for the slope, agreeing with the padded convolution to the digits shown in the table. The four values in Table~\ref{tab:numerical-packets} give $c\simeq 3.8693\times10^{-4}$. The last two differ relatively by $1.13\times10^{-5}$.

We independently evolved the data on tori of side $2\pi N$ by a Fourier--Galerkin method. With $a_j$ the ordinary Fourier series coefficients, the sampled initial transform contributes $h^3(2\pi)^{-3/2}\widehat u_0(hj)$ before discrete normalization. We retained the rectangle $|j_i|\le M_i$, where $M=N(7/4,5/6,1/3)$, and evaluated each quadratic product on a transform grid with more than $3M_i$ points in direction $i$. This eliminates quadratic aliasing in every retained mode. An explicit fourth-order Runge--Kutta method advanced the coefficients, with unaveraged torus $L^2$ norms. On the same lattice its initial derivative agrees with the direct convolution at the displayed precision. The entries for $N=48$ use $\Delta t=0.00125$ through $t=0.0025$ and a separate run with $\Delta t=0.005$ for longer times.

\begin{table}[htbp]
\centering
\caption{Initial slope from Fourier quadrature (left) and the high-frequency tail of the evolved periodic solution at $N=48$ (right). Each ratio uses the initial slope on its own lattice.}
\label{tab:numerical-packets}
\begin{tabular}{rr@{\hspace{2.5em}}rrr}
\hline
\multicolumn{2}{c}{Whole-space convolution} & \multicolumn{3}{c}{Periodic evolution at $N=48$}\\
$N$ & $c_h$ & $t$ & $H_1(t)$ & $H_1(t)/(c_h t)$\\
\hline
24  & $3.9661580\times10^{-4}$ & 0.00125 & $4.8253462\times10^{-7}$ & 0.998244\\
48  & $3.8670676\times10^{-4}$ & 0.00250 & $9.6337466\times10^{-7}$ & 0.996491\\
96  & $3.8693717\times10^{-4}$ & 0.00500 & $1.9199894\times10^{-6}$ & 0.992995\\
192 & $3.8693279\times10^{-4}$ & 0.01000 & $3.8130860\times10^{-6}$ & 0.986041\\
    &                     & 0.02000 & $7.5197647\times10^{-6}$ & 0.972283\\
    &                     & 0.04000 & $1.4623051\times10^{-5}$ & 0.945358\\
\hline
\end{tabular}
\end{table}

The tail grows from zero and its normalized slope approaches one at early times. At $t=0.02$, increasing $N$ from $48$ to $72$ at fixed physical cutoffs and time step changes $H_1(t)$ from $7.519765\times10^{-6}$ to $7.523792\times10^{-6}$, a relative change of $5.4\times10^{-4}$. With $N=24$, $\Delta t=0.005$ and $t=0.04$, enlarging the physical cutoffs to $(9/4,1,1/2)$ changes the tail relatively by $2.5\times10^{-11}$. These are refinement differences for this smooth initial-value problem.

\begin{figure}[htbp]
\centering
\begin{tikzpicture}
\begin{axis}[width=0.81\linewidth,height=5.2cm,
  xmin=0,xmax=0.041,ymin=0,ymax=1.20,
  xtick={0,0.01,0.02,0.03,0.04},ytick={0,0.25,0.5,0.75,1.0},
  scaled ticks=false,xticklabel style={/pgf/number format/fixed,/pgf/number format/precision=2},
  xlabel={Time $t$},ylabel={Energy in units of $10^{-10}$},
  axis lines=left,tick align=outside,ymajorgrids,grid style={gray!22},
  label style={font=\small},tick label style={font=\footnotesize},
  legend style={at={(0.015,0.975)},anchor=north west,draw=none,fill=white,font=\footnotesize},
  legend cell align=left]
\addplot[color=teal!65!black,thick,mark=triangle*,mark size=1.55pt] coordinates {(0.0000,0.00000000) (0.0050,0.01854185) (0.0100,0.07356926) (0.0150,0.16419740) (0.0200,0.28955770) (0.0250,0.44879755) (0.0300,0.64108008) (0.0350,0.86558389) (0.0400,1.12150276)};
\addlegendentry{Cumulative signed transfer}
\addplot[color=blue!62!black,dashed,thick,mark=o,mark size=1.75pt] coordinates {(0.0000,0.00000000) (0.0050,0.01843180) (0.0100,0.07269813) (0.0150,0.16128823) (0.0200,0.28273431) (0.0250,0.43561046) (0.0300,0.61853170) (0.0350,0.83015295) (0.0400,1.06916809)};
\addlegendentry{High-band kinetic energy}
\addplot[color=orange!75!black,dashdotted,thick,mark=square*,mark size=1.3pt] coordinates {(0.0000,0.00000000) (0.0050,0.00011005) (0.0100,0.00087114) (0.0150,0.00290918) (0.0200,0.00682339) (0.0250,0.01318709) (0.0300,0.02254839) (0.0350,0.03543095) (0.0400,0.05233468)};
\addlegendentry{Cumulative high-band dissipation}
\end{axis}
\end{tikzpicture}
\caption{Energy generated above the directional cutoff $K=1$, on the periodic grid with frequency spacing $1/48$ and time step $0.005$. The cumulative signed transfer, computed on the low-band side of the cutoff, supplies both the measured high-band energy and the viscous loss. Markers show the time levels of the calculation.}\label{fig:packet-flux}
\end{figure}
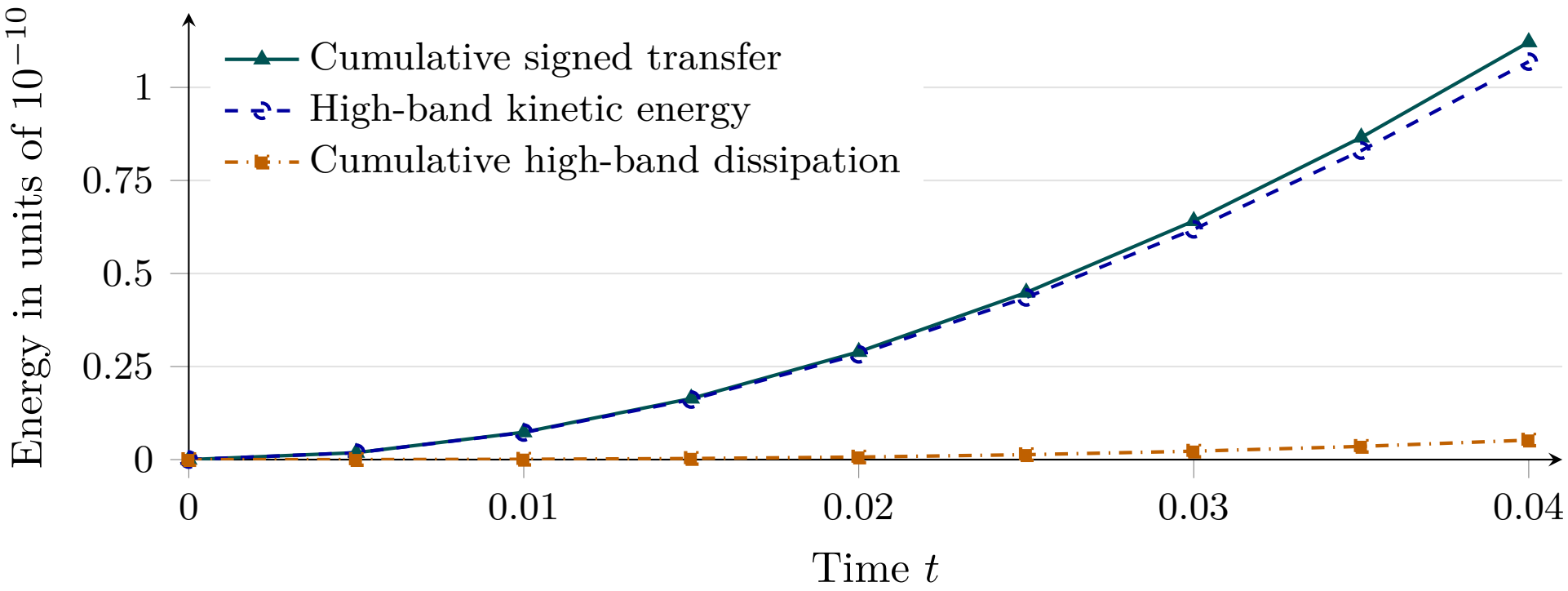

We also tested the sign and magnitude of the directional energy transfer. At each Runge--Kutta stage we computed the signed flux on the low side as $-\operatorname{Re}\langle P_1u,N(u)\rangle$ and the high-side dissipation as $\|\nabla Q_1u\|_2^2$. We integrated both with the Runge--Kutta weights and independently obtained the terminal energy from the high Fourier coefficients. For $N=48$, $\Delta t=0.005$ and $t=0.04$, the three quantities are
\begin{align*}
 \tfrac12 H_1(t)^2 &= 1.06916809\times10^{-10},\qquad
 \int_0^t\|\nabla Q_1u\|_2^2\,dr=5.23346834\times10^{-12},\\
 \int_0^t\Pi_1\,dr &=1.12150276\times10^{-10}.
\end{align*}
Defining the relative residual as the absolute mismatch in
$H_1(t)^2/2+\int_0^t\|\nabla Q_1u\|_2^2\,dr=\int_0^t\Pi_1\,dr$
divided by the larger absolute side, we obtain $1.02\times10^{-8}$ from unrounded values. At $N=24$ and the same final time, successive time steps $0.01,0.005,0.0025$ give residuals $1.64\times10^{-7},1.02\times10^{-8},6.33\times10^{-10}$. In this unforced test, the positive net transfer accounts for both the energy in the generated tail and the energy already dissipated there. The periodic computation tests this short-time mechanism and its balance. The whole-space initial slope is supplied separately by the Fourier quadrature. Figure~\ref{fig:packet-flux} shows the time history of all three balance terms.

\section{Conclusions}
Kinetic energy measured in a cylinder yields two tests for a three-dimensional viscous flow. At a single observation time, the ratio between local and total velocity norms fixes a transverse wavenumber above which a quantified amount of energy must lie. The directional energy balance then bounds the preceding signed transfer after direct forcing and the surviving initial tail have been accounted for. Over an interval, the radius, axial length and local energy give a separate lower bound on accumulated dissipation. The logarithmic loss in that bound persists for smooth solenoidal fields.

The short-time packet calculation resolves the division of the energy transferred across the observed cutoff. At $t=0.04$ about $4.7\%$ of the cumulative transfer has already been dissipated in the high band. For the compact cylindrical fields, the log-slope diagnostic resolves the leading coefficient well before the normalized dissipation reaches its limiting value.

A remaining question is whether the equation imposes a smaller range of admissible durations than finite dissipation alone, when the forcing is confined to large scales. Proposition~\ref{prop:capsharp} determines the sharp spatial logarithm. Constructing trajectories that approach the temporal threshold in Corollary~\ref{cor:residence} under a prescribed low-frequency force would address the dynamical sharpness of that threshold.

\section*{Declarations}
\noindent\textbf{Funding.} The author received no funding for this work.\par
\noindent\textbf{Competing interests.} The author declares no competing interests.\par
\noindent\textbf{Data and code availability.} The archive that contains the Python programs and numerical values underlying Section~\ref{sec:numerics} can be made available upon reasonable request. All initial fields and parameter choices are specified in the article.

\end{document}